\documentclass[11pt]{article}
\usepackage{authblk}    
\usepackage[a4paper,margin=1in]{geometry}
\usepackage{xcolor}

\usepackage{mathtools} 
\usepackage{amssymb}   
\usepackage{amsthm}
\usepackage{mathrsfs}  
\usepackage{upgreek}   
\usepackage{physics}   

\DeclareMathOperator*{\argmin}{arg\,min}

\usepackage{graphicx}
\usepackage{subcaption}
\usepackage{booktabs}
\usepackage{gnuplot-lua-tikz} 
\graphicspath{{figs/}} 

\usepackage[title]{appendix}
\usepackage{nomencl} 
\makenomenclature

\usepackage[normalem]{ulem} 
\usepackage{verbatim}       

\usepackage[commandnameprefix=always]{changes}
\definechangesauthor[name={Pau}, color=blue]{PA}
\definechangesauthor[name={Amadeu}, color=teal]{AM}

\usepackage[pagebackref=true]{hyperref}
\hypersetup{colorlinks=true,linkcolor=blue,citecolor=red}

\theoremstyle{plain}
\newtheorem{thm}{Theorem}[section]

\newtheorem{prop}[thm]{Proposition}

\theoremstyle{definition}
\newtheorem{defn}[thm]{Definition}

\theoremstyle{remark}
\newtheorem{rem}[thm]{Remark}

\newcommand{\redSpace}{U_h^\Sigma} 
\newcommand{\Ip}{I_\mathrm{p}}
\newcommand{\Iv}{I_\mathrm{v}}
\newcommand{\phip}{\phi_\mathrm{p}}
\newcommand{\phiv}{\phi_\mathrm{v}}
\newcommand{\Is}{I_\mathrm{s}}

\newcommand{\cc}{\mathrm{c}}     
\newcommand{\st}{\mathrm{s}}     
\newcommand{\un}{\mathrm{u}}     
\newcommand{\hr}{\mathrm{s}}     
\newcommand{\pr}{\mathrm{p}}     
\newcommand{\vr}{\mathrm{v}}     
\newcommand{\torus}{T}           
\newcommand{\T}{\mathbb{T}}      
\newcommand{\ee}{\,\mathrm{e}}   
\newcommand{\TM}{\mathcal{T}}    
\newcommand{\tM}{\tau}           
\DeclareMathAlphabet{\mathpzc}{OT1}{pzc}{m}{it}
\newcommand{\iM}{\mathpzc{f}}    
\newcommand{\Fh}{f_{h}}          
\newcommand{\Text}{T_{\mathrm{ext}}}  
\newcommand{\Tint}{T_{\mathrm{int}}}  
\newcommand{\Pext}{P_{\mathrm{ext}}}  

\newcommand{\bZ}{\boldsymbol{Z}} 
\newcommand{\bX}{\boldsymbol{X}} 
\newcommand{\bz}{\boldsymbol{z}} 
\newcommand{\bx}{\boldsymbol{x}} 
\newcommand{\bJ}{I}              
\newcommand{\bI}{\boldsymbol{I}} 
\newcommand{\bphi}{\phi}         
\newcommand{\tbphi}{\hat{\bphi}} 
\newcommand{\bnu}{\nu}           

\newcommand{\nup}{\nu_{\pr}}     
\newcommand{\nuv}{\nu_{\vr}}     

\newcommand{\lambdaL}{\lambda^0} 
\newcommand{\bnuL}{\nu^0}        
\newcommand{\hL}{h^0}            
\newcommand{\nupL}{\nu_{\pr}^0}  
\newcommand{\nuvL}{\nu_{\vr}^0}  
\newcommand{\frL}{\omega^0}
\newcommand{\bzeta}{\mathcal{K}}      
\newcommand{\bK}{\boldsymbol{K}}      
\newcommand{\bk}{\boldsymbol{k}}      

\newcommand{\tT}{\widehat{T}} 

\newcommand{\NHIM}{\Lambda}           
\newcommand{\SecGlobal}{\mathscr{S}}  
\newcommand{\SecLocal}{\Sigma}        
\newcommand{\SecMinus}{\Sigma_{-}}    
\newcommand{\SecPlus}{\Sigma_{+}}      
\newcommand{\SecPlusMinus}{\Sigma_{\pm}} 
\newcommand{\NHIMh}{\NHIM_{h}}        
\newcommand{\NHIMhred}{\NHIM^{\SecLocal}_{h}} 
\newcommand{\NHIMc}{\NHIM_{c}}        

\newcommand{\gf}{\mathcal{L}}	

\newcommand{\gft}{\widetilde{\gf}}	

\newcommand{\domain}{A}     

\newcommand{\error}{\epsilon}

\newcommand{\flow}{\Phi}

\newcommand{\tin}{t_\mathrm{in}}
\newcommand{\tout}{t_\mathrm{out}}
\newcommand{\nftrans}{\Psi} 

\newcommand{\pPO}{\gamma_\pr}     
\newcommand{\vPO}{\gamma_\vr}     
\newcommand{\HO}{\eta}                
\newcommand{\channel}{\Gamma}                

\newcommand{\depSet}{\mathcal{D}}   
\newcommand{\arrSet}{\mathcal{A}}   

\title{Faster and larger vertical drift trajectories in the SR3BP using 2-round transition maps}
\author[1]{Amadeu Delshams} 
\author[2]{Pablo Roldan\thanks{Corresponding author: Pablo.Roldan@upc.edu}} 
\affil[1]{Laboratory of Geometry and Dynamical Systems and IMTech, UPC}
\affil[2]{Departament de Matem\`atiques, Universitat Polit\`ecnica de Catalunya}

\begin{document}
\maketitle
\begin{center}
\emph{Dedicated to Professor Carles Sim\'o on the occasion of his 80th birthday.}
\end{center}
\begin{abstract}
We establish the existence of large-amplitude vertical drift trajectories in the Sun--Earth Spatial Restricted Three-Body Problem at a fixed Jacobi constant slightly below that of the collinear libration point $L_1$. On this energy level, the flow admits a 3D Normally Hyperbolic Invariant Manifold (NHIM) diffeomorphic to $\mathbb{S}^3$, which contains many 2D KAM invariant tori parameterized by their vertical amplitude relative to the ecliptic plane. Combining the Birkhoff Normal Form near $L_1$ with transition maps associated with four 2-round homoclinic trajectories to the NHIM, we construct a time-minimizing guiding orbit and prove that it is shadowed by a true trajectory drifting between the vicinities of invariant tori---starting near the planar Lyapunov periodic orbit on this energy level and reaching a significantly larger vertical distance from the ecliptic plane. Compared with previous constructions based on two 1-round homoclinic trajectories, our approach substantially enlarges the vertical drift range while markedly reducing the total drift time, owing to the larger jump in vertical action achieved per homoclinic excursion.
\end{abstract}
\section{Introduction}

Homoclinic orbits are increasingly utilized in astrodynamics for the design of low-energy spacecraft trajectories~\cite{Simo99,KoonLMR00,KoonLMR00a,LoWBHMCR01,Lo:2002b,CanaliasM06,Heiligers18}. In particular, homoclinic connections associated with the collinear libration point $L_1$ have been exploited across various primary systems---for example, in the Sun--Earth Restricted Three-Body Problem (R3BP) to design Earth-to-$L_1$-and-return transfers, as famously implemented in the Genesis mission~\cite{HowellBL97,KoonLMR00a}. Most existing studies, however, focus on the planar R3BP, whereas comparatively few works address out-of-plane dynamics that depart significantly from the primaries' orbital (ecliptic) plane~\cite{CapinskiR12,DelshamsGR13,DelshamsGR16,BarcelonaHaroMondelo24,DelshamsGR26,AndersonDGR26,BarcelonaHM26,michaels2026space}.

In the Spatial Restricted Three-Body Problem (SR3BP), the libration point $L_1$ is a saddle--center--center equilibrium of the three-degree-of-freedom Hamiltonian $H$. Its associated 4D center manifold $\NHIM$ is a Normally Hyperbolic Invariant Manifold (NHIM), endowed with 5D stable and unstable manifolds, $W^{\st}(\NHIM)$ and $W^{\un}(\NHIM)$, associated with the hyperbolic directions. Along any trajectory, the Hamiltonian $H = h$---or, equivalently, the Jacobi constant $c = -2h$---is conserved.

The methodology developed in this paper applies to any SR3BP system and, more generally, to three-degree-of-freedom Hamiltonian systems possessing a saddle--center--center equilibrium (see~\cite{AndersonDGR26}). For definiteness, we focus on the Sun--Earth system with mass parameter $\mu = 3.040423398444176 \times 10^{-6}$, where the Jacobi constant at $L_1$ is $c_1 = 3.00090$ (corresponding to the energy value $h_1 = -1.50045$). Restricting the dynamics to the fixed energy level $C = c = 3.00088$ ($h = -1.50044$), slightly below the critical value $c_1$, yields a 3D NHIM,
\[
\NHIMc := \NHIM \cap \{C = c\} = \NHIM \cap \{H = h\} =: \NHIMh.
\]
By the positive definiteness of the quadratic part of the Hamiltonian restricted to the center directions---see~\eqref{eq:H2}--\eqref{eq:CharExpSunEarth}---the energy surface $\NHIMh$ is diffeomorphic to the 3-sphere $\mathbb{S}^3$~\cite{CapinskiR12}. On this 3-sphere, the invariant object of minimal vertical amplitude (lying entirely in the ecliptic plane) is the planar Lyapunov periodic orbit, whereas the invariant object of maximal vertical amplitude is the vertical Lyapunov periodic orbit. Between these two periodic orbits, $\NHIMh$ contains a Cantor-like family of 2D KAM invariant tori---occupying full measure up to a remainder of exponentially small relative measure~\cite{DelshamsG96}---parameterized by their vertical amplitude relative to the ecliptic plane.
The quasi-periodic orbits on these tori are usually called \emph{Lissajous orbits}.

Within the 3D NHIM $\NHIMc$, these 2D invariant tori act as topological barriers that prevent vertical drift; however, trajectories escaping along the hyperbolic manifolds can bypass them. Our main result establishes the existence of SR3BP trajectories that drift from the vicinity of an invariant torus near the planar Lyapunov periodic orbit (close to the ecliptic plane) to the vicinity of another invariant torus located at a significantly larger vertical distance from the ecliptic plane. Quantitatively, this result can be stated as follows.

\begin{thm}[Main Result]
\label{thm:main}
In Birkhoff Normal Form (BNF) coordinates~\eqref{eq:BNFcoordinates}, there exist trajectories of the Sun--Earth SR3BP on the energy level $C = 3.00088$ whose vertical action---measured from the planar Lyapunov periodic orbit---grows from $1 \times 10^{-3}$ to $1.2 \times 10^{-2}$ over $110$ time units (TU). In physical units, this corresponds to an increase in the maximum vertical distance to the ecliptic plane from $54.3\times 10^3\text{ km}$ to $351.9\times 10^3\text{ km}$ over $17.5\text{ years}$.
\end{thm}

For comparison, recent works~\cite{DelshamsGR26,AndersonDGR26} established the existence of trajectories whose vertical action grows from $1 \times 10^{-3}$ to $7 \times 10^{-3}$ over $260$ time units.
Also for comparison, the SOLAR-1 mission~\cite{michaels2026space} design required a Sun-Earth $L_1$ Lissajous orbit whose Sun-Earth-Vehicle (SEV) angle remains between 4
and 13 degrees. The maximum vertical distance attained in our Main Result corresponds precisely to 13 degrees.

Our approach therefore substantially enlarges the vertical drift range while markedly reducing the total drift time.
This improvement relies on exploiting four 2-round (or secondary) homoclinic trajectories to $\NHIM$, encoding the dynamics near them in four associated \emph{transition maps}, rather than the two 1-round (or primary) homoclinic trajectories used in previous studies. By an \emph{$N$-round homoclinic trajectory} to $\NHIM$, we mean a homoclinic solution that makes $N$ revolutions around the Earth before returning to a neighborhood of $L_1$. Although a single 2-round excursion has a longer exterior flight duration than a 1-round excursion, the substantially larger jump in vertical action achieved per excursion results in a shorter overall drift time.

\begin{figure}
    \centering
	\scalebox{1.0}{\input{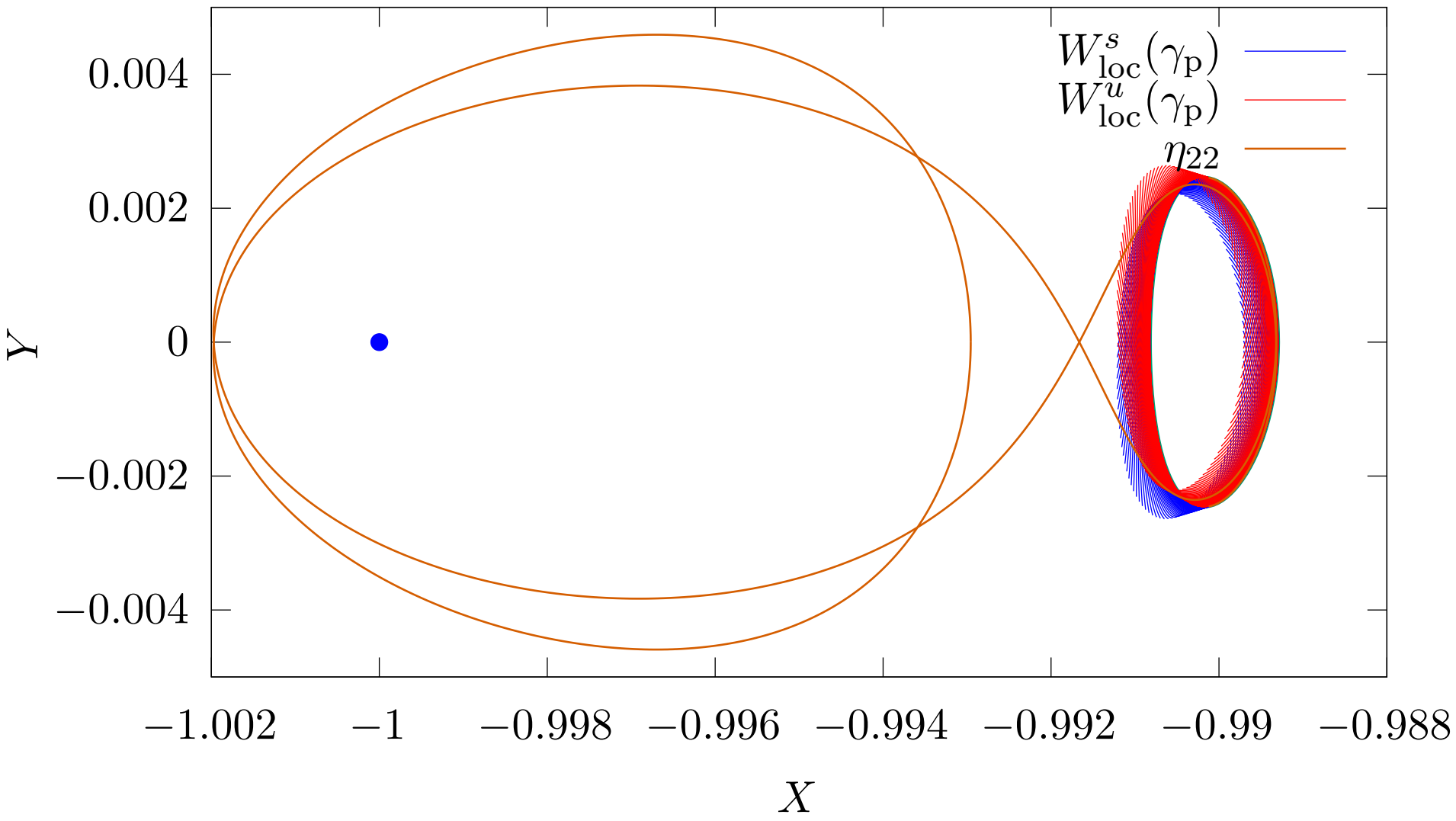}}
	\caption{Local stable (in blue) and unstable manifolds (in red) of the planar Lyapunov periodic orbit $\pPO$ extending up to the boundary of the neighborhood $U$ along the stable/unstable directions, together with its 2-round homoclinic trajectory $\HO_{22}$.}
	\label{fig:homocl_orbit22_lyap_neighb}
\end{figure}

The physical and geometric mechanism behind this gain is as follows. Each of the four 2-round homoclinic trajectories departs from a fixed neighborhood $U$ of $\NHIM$ by shadowing a 1-round homoclinic trajectory until reaching a point of closest intermediate approach to $\NHIM$, whose distance governs the delay between consecutive passes near $\NHIM$. Instead of entering $U$ at that point, the trajectory switches to shadowing a second (either the same or another) 1-round homoclinic trajectory for an additional revolution before finally returning to $U$. The larger this minimum intermediate distance from $\NHIM$, the shorter the intermediate delay compared with two separate 1-round excursions, and the greater the potential for vertical action growth---since the trajectory remains farther from $\NHIM$, where the vertical action is nearly conserved. This behavior is already clearly visible in the homoclinic trajectories associated with the planar Lyapunov periodic orbit (see Figure~\ref{fig:homocl_orbit22_lyap_neighb}).

The key step in this paper for obtaining drift trajectories is to construct a \emph{guiding orbit} that achieves the desired vertical drift in the shortest possible drift time. Here, a guiding orbit is a sequence of iterates generated by composing the four 2-round transition maps with the inner map on the NHIM.
Among the four transition maps associated with these four 2-round homoclinic trajectories, one in particular---denoted by $\tM_{22}$---produces the largest vertical jumps within two regions called \emph{drift highways}. To minimize the total drift time, the algorithm presented in Section~\ref{sec:Shortest-time} exploits $\tM_{22}$ inside these drift highways, while using the inner map together with the remaining transition maps to steer the trajectory back into a drift highway as quickly as possible (see Figure~\ref{fig:diffusion_shortest_path_2rounds}).

Let us stress that the standard approach to encoding the outer dynamics of homoclinic connections to $\NHIM$ is via the \emph{scattering map}~\cite{DelshamsLS00}, which maps the asymptotic past of a homoclinic point on $\NHIM$ to its asymptotic future. An alternative is the \emph{transition map}~\cite{DelshamsGR13}, which maps the projection onto $\NHIM$ of the initial point of a \emph{homoclinic segment} to that of its final point (see Section~\ref{sec:4DTransitionMap}). Although the scattering and transition maps are related via the inner dynamics on $\NHIM$, the transition map offers the practical advantage of being directly computable through numerical integration, whereas evaluating the scattering map requires computing both the transition map and the inner flow. For this reason, we adopt the transition map as our primary tool in this work.

\begin{figure}[ht]
\scriptsize
    \centering
	\resizebox{\linewidth}{!}{\input{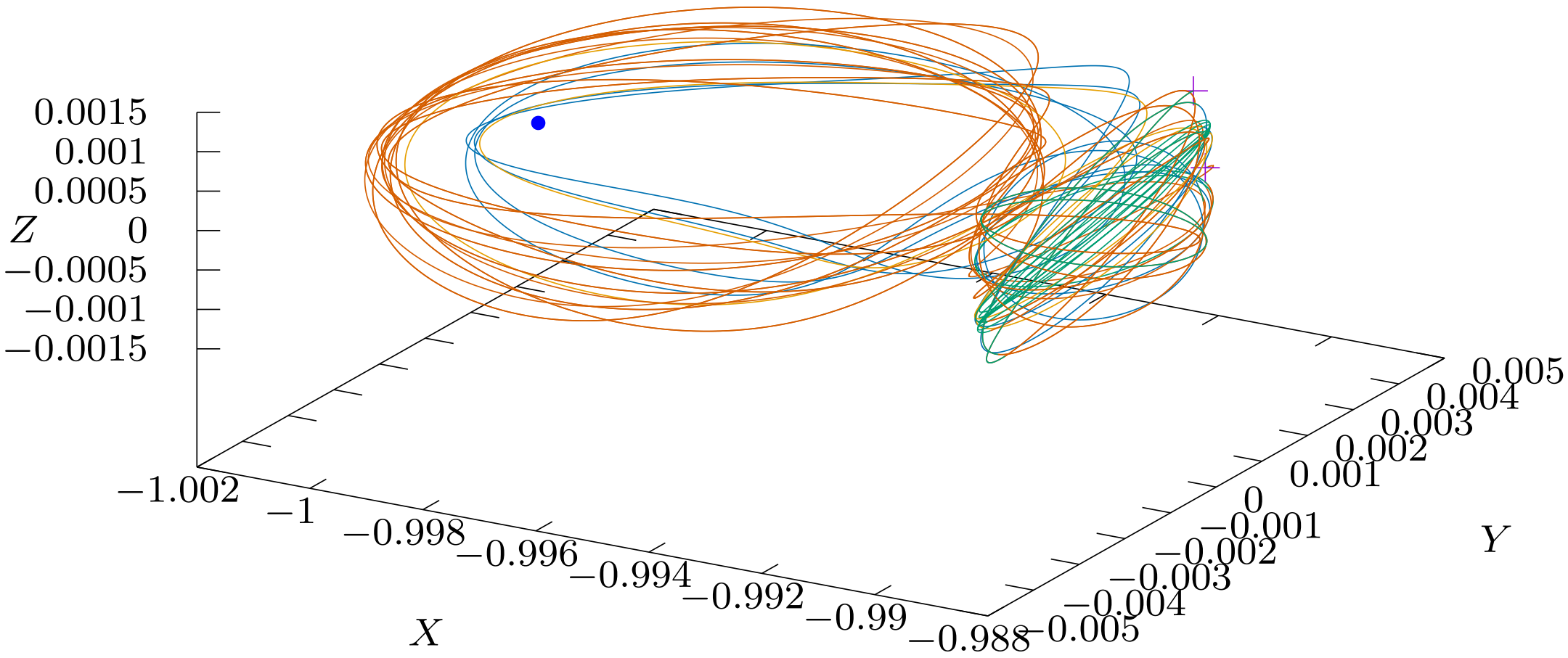}}
\caption{Time-minimizing vertical drift trajectory in the Sun--Earth SR3BP at $C = 3.00088$, obtained by shadowing an optimal guiding orbit (see Section~\ref{sec:Shortest-time} for details).}
\label{fig:drift-trajectory}
\end{figure}

The proof of our main result is semi-analytical and proceeds in seven steps, which correspond to the organization of the paper as follows:
\begin{enumerate}
  \item \emph{Local Birkhoff Normal Form.} Section~\ref{sec:preliminaries} introduces the SR3BP equations of motion, the Birkhoff Normal Form (BNF) around $L_1$, and the local Poincaré sections. In Section~\ref{subsec:NHIM}, we numerically compute the BNF in a neighborhood $U$ of $L_1$ up to order $M = 16$, ensuring a negligible truncation error relative to the full flow.
  \item \emph{Two-round homoclinic segments.} Section~\ref{sec:homoclinics} introduces the four 2-round homoclinic trajectories obtained by matching orbits starting and ending on the boundary $\partial U$ of $U$; the exterior portions of these trajectories are called \emph{2-round homoclinic segments}. Their numerical computation is carried out in Section~\ref{subsec:Homoclinic connections}.
  \item \emph{4D transition maps.} Section~\ref{sec:4DTransitionMap} defines the four associated 4D 2-round transition maps, and Section~\ref{sec:numerical_TM} details their evaluation along a finite grid of $12$ selected 2D invariant tori.
  \item \emph{2D reduced transition maps.} As explained in Section~\ref{sec:reduced_TM}, because the energy is fixed, restricting to an appropriate local Poincaré section reduces the dynamics to the four associated 2D reduced transition maps acting on 1D invariant curves; their numerical computation is also presented in Section~\ref{sec:numerical_TM}.
  \item \emph{Generating functions.} In Section~\ref{subsec:Semi-analytical_transition_maps}, we reconstruct the generating functions of these four reduced transition maps via polynomial--Fourier approximation.
  \item \emph{Time-minimizing guiding orbits.} Section~\ref{sec:shadowing} defines guiding orbits, pseudo-tra\-jec\-to\-ries, and shadowing trajectories. By minimizing the total drift time over admissible sequences combining the four 2-round transition maps with the BNF inner map, we construct in Section~\ref{sec:Shortest-time} optimal guiding orbits, which correspond to \emph{pseudo-trajectories} of the full system formed by concatenating homoclinic and inner segments.
  \item \emph{Analytical shadowing.} Finally, at the end of Section~\ref{sec:Shortest-time}, we apply the analytical shadowing theorem from Section~\ref{sec:shadowing} to establish that this time-minimizing guiding orbit is shadowed by a true drift trajectory of the SR3BP (illustrated in Figure~\ref{fig:drift-trajectory}), thereby proving Theorem~\ref{thm:main}.
\end{enumerate}

This work is warmly dedicated to Professor Carles Sim\'o on the occasion of his 80th birthday. His foundational contributions to dynamical systems and celestial mechanics established many of the analytical and numerical tools used throughout this paper---from proving the transversality of homoclinic connections to center manifolds near collinear libration points~\cite{LlibreMS85}, to developing effective high-order Birkhoff Normal Form computations around $L_1$ and characterizing the family of 2D invariant tori inside the center manifold of the SR3BP~\cite{Simo98,Simo99,GomezLMS01}.

\section{Preliminaries and BNF}
\label{sec:preliminaries}

The Hamiltonian of the SR3BP in synodic (rotating) coordinates for a body of negligible mass (such as a spacecraft or satellite) in the Sun--Earth system is given by
\[
H = \frac{1}{2}(P_X^2 + P_Y^2 + P_Z^2) + YP_X - XP_Y - \frac{1-\mu}{r_\mathrm{S}} - \frac{\mu}{r_\mathrm{E}} - \frac{1}{2}\mu(1-\mu),
\]
where the Sun is located at $(\mu,0,0)$, the Earth at $(\mu-1,0,0)$, and
\[
r_\mathrm{S} = \sqrt{(X-\mu)^2 + Y^2 + Z^2}, \qquad r_\mathrm{E} = \sqrt{(X-\mu+1)^2 + Y^2 + Z^2}
\]
denote the distances to the Sun and the Earth, respectively, and the mass parameter is $\mu = 3.040423398444176 \times 10^{-6}$.

\begin{figure}[ht]
	\centering
	\includegraphics[width=0.5\linewidth]{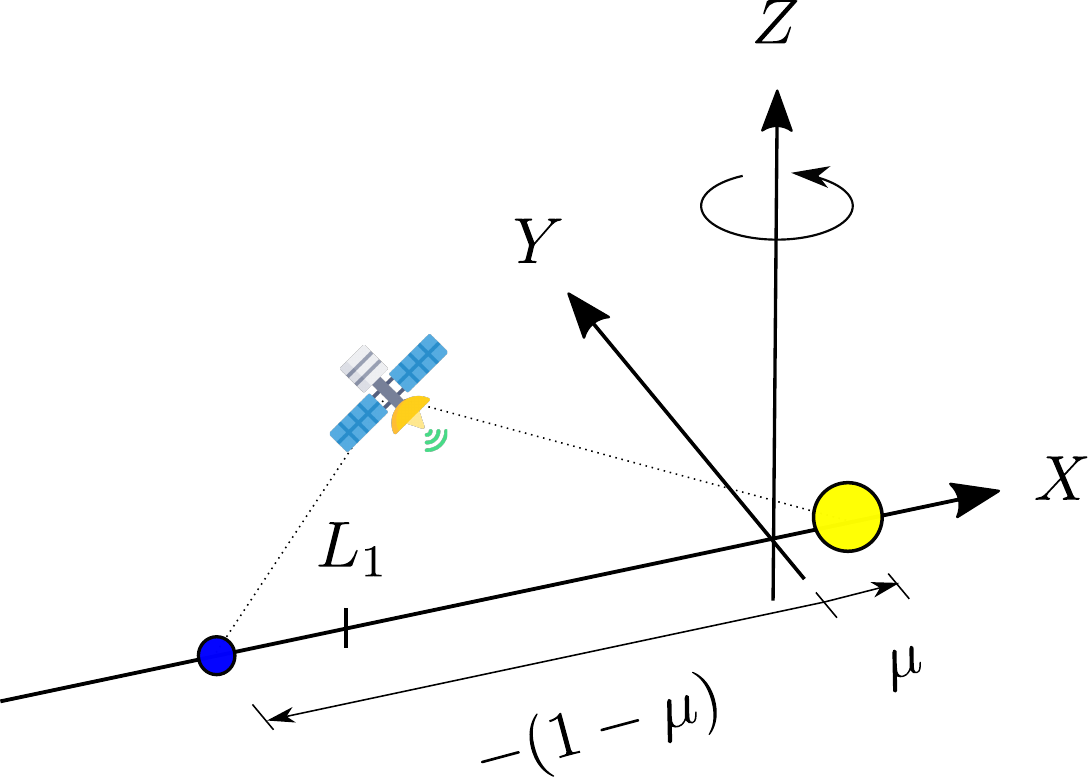}
	\caption{Schematic locations of the Sun (in yellow), the Earth (in blue), a spacecraft, and the equilibrium point $L_1$.}
	\label{fig:SR3BP}
\end{figure}

The libration point $L_1$ lies between the Sun and the Earth and is of type center $\times$ center $\times$ saddle. We fix the energy level to $C = c$ close to that of $L_1$, where $C = -2H$ is the \emph{Jacobi constant}, used more classically than the energy $H$. In the Sun--Earth system, $c_1 = C(L_1) = 3.00090$; in our computations, we set $c = 3.00088$.

Because $c$ is sufficiently close to $c_1$, the flow possesses a unique 3D NHIM $\NHIMc$ near $L_1$, with associated invariant manifolds $W^\st(\NHIMc)$ and $W^\un(\NHIMc)$. Moreover, $\NHIMc \simeq \mathbb{S}^3$ contains ``many'' closely spaced 2D invariant tori~\cite{DelshamsG96}.

\subsection{Birkhoff Normal Form (BNF)}

After a translation, a scaling, and a linear symplectic change of variables, the quadratic part of the Hamiltonian around $L_1$ takes the form~\cite{JorbaM99}
\begin{equation}
\label{eq:H2}
H_{2} = \lambdaL Q_{1} P_{1} + \nupL\frac{Q_{2}^{2}+P_{2}^{2}}{2} + \nuvL\frac{Q_{3}^{2}+P_{3}^{2}}{2} =: 
\lambdaL \Is + \nupL \Ip + \nuvL \Iv,
\end{equation}
with
\begin{equation}
\label{eq:CharExpSunEarth}
\lambdaL = 2.532659174052968, \quad \nupL = 2.086453564223108, \quad \nuvL = 2.015210662996639,
\end{equation}
where the actions $\Is$, $\Ip$, and $\Iv$ are first integrals of $H_2$. We can transform $H$ into its Birkhoff Normal Form (BNF) of order $M \geq 2$ provided that, for every $s = 3, \dots, M$, the following divisors are not zero:
\begin{align}
\alpha_{s} = \alpha_{s}(\mu) &\coloneqq \min \left|k_{\mathrm{h}}\lambda^0 + \mathrm{i}\left(k_{\mathrm{p}}\nu_{\mathrm{p}}^0 + k_{\mathrm{v}}\nu_{\mathrm{v}}^0\right)\right| \nonumber \\
&= \min \sqrt{k_{\mathrm{h}}^{2} (\lambda^0)^{2} + \left(k_{\mathrm{p}}\nu_{\mathrm{p}}^0 + k_{\mathrm{v}}\nu_{\mathrm{v}}^0\right)^{2}}\label{eq:alphas} \\
&= \min \abs{k_{\mathrm{p}}\nu_{\mathrm{p}}^0 + k_{\mathrm{v}}\nu_{\mathrm{v}}^0} > 0, \nonumber
\end{align}
where the first two minima are taken over $k_{\mathrm{h}}, k_{\mathrm{p}}, k_{\mathrm{v}} \in \mathbb{Z}$ satisfying $0 < \left|k_{\mathrm{h}}\right| + \left|k_{\mathrm{p}}\right| + \left|k_{\mathrm{v}}\right| \leq s$, and the third is taken over $k_{\mathrm{p}}, k_{\mathrm{v}} \in \mathbb{Z}$ satisfying $0 < \abs{k_{\mathrm{p}}} + \abs{k_{\mathrm{v}}} \leq s$. By construction, $\alpha_{3} \geq \alpha_{4} \geq \cdots \geq \alpha_{M}$.

Evaluating the divisors~\eqref{eq:alphas} for the frequencies $\nupL$, $\nuvL$ given in~\eqref{eq:CharExpSunEarth} yields
\begin{align*}
\alpha_{3} = \dots = \alpha_{26} &= 0.21372870367940491, \\
\alpha_{27} &= 0.16289523110846341, \\
\alpha_{28} &= 0.091652329881995109, \\
\alpha_{29} &= 0.020409428655526807.
\end{align*}
Thus, $\alpha_{s}$ remains bounded away from zero at approximately $0.21$ up to order $M=26$, ensuring that the BNF remains well-conditioned and reliable up to this order.

\begin{rem}
Small divisors arise from rational approximations $-k_{\mathrm{p}}/k_{\mathrm{v}}$ of the frequency ratio $\frL \coloneqq \nuvL / \nupL$. In the Sun--Earth system, $\frL = 0.9658545474253123$ admits the truncated continued fraction expansion
\[
\frL \approx 1 + \frac{1}{-29 + \frac{1}{-3 + \frac{1}{-2}}}.
\]
Consequently, the nearest integer to $(1 - \frL)^{-1}$ is $29$, which sets the dominant resonance order of $\frL$. This implies that $28/29$ is an exceptionally close rational approximation of $\frL$, with a residual of $\frL - 28/29 \approx 3.373 \times 10^{-4}$ (and no better rational approximation exists with a denominator smaller than $29$).
\end{rem}

\begin{rem}
At order $29$, the small divisors drop by an order of magnitude to approximately $0.02$. To maintain accuracy at higher orders or larger action values—such as those corresponding to halo orbits—a partial normal form (such as the Birkhoff--Gustavson Normal Form) that retains resonant terms would be preferable.
\end{rem}

In our computations, we truncate the BNF of $H$ at order $M = 16$ to approximate the NHIM $\NHIM$ and its stable and unstable manifolds. We denote the BNF coordinates by
\begin{equation}\label{eq:BNFcoordinates}
(x, y, I, \phi) = (x, y, \Ip, \Iv, \phip, \phiv) \in U = [-\delta, \delta]^{2} \times [0, I^{\max}] \times \mathbb{T}^{2},
\end{equation}
where $I^{\max}:=\left(\Ip^{\max},\Iv^{\max}\right)$ and $[0, I^{\max}]:=[0, \Ip^{\max}]\times[0, \Iv^{\max}]$.  Theoretical and numerical remainder estimates \cite{AndersonDGR26} yield a remainder bound of the order of $3 \times 10^{-7}$ on $U$ for $\Ip^{\max}, \Iv^{\max}= 52\times 10^{-3}$ and $\delta = 10^{-3}$; moreover, along the hyperbolic directions on the fixed energy level $c = 3.00088$, the BNF domain can be extended up to $\delta = 0.1$ while keeping the orbit truncation error below $3 \times 10^{-7}$ \cite{AndersonDGR26}.

Under the canonical change $(X,Y,Z,P_X,P_Y,P_Z)=\nftrans(x, y, I, \phi)$ to the BNF coordinates~\eqref{eq:BNFcoordinates},
the transformed Hamiltonian splits as $H \circ \nftrans = \mathcal{Z} + \mathcal{R} = \mathcal{Z}_M + \mathcal{R}_M$. The integrable part $\mathcal{Z} = \mathcal{Z}(\bI) = \mathcal{Z}(\Is, \Ip, \Iv)$ depends only on the actions $\bI = (\Is, \Ip, \Iv)$, where $\Is = xy$ represents the saddle component with conjugate hyperbolic variables $(x, y)$, and $I = (\Ip, \Iv)$ denotes the center actions with conjugate angles $\phi = (\phip, \phiv)$. The subscripts $\mathrm{s}$, $\mathrm{p}$, and $\mathrm{v}$ stand for the \emph{saddle}, \emph{planar}, and \emph{vertical} components, respectively.

Neglecting the remainder $\mathcal{R}$, the flow $\flow_t$ inside $U$ is governed by $\mathcal{Z}(\bI)$ and takes the explicit form
\begin{equation}
\label{eq:flow_NF}
x(t) = \ee^{t\lambda}x(0), \quad y(t) = \ee^{-t\lambda} y(0), \quad I(t) = I(0), \quad \phi(t) = \phi(0) + t\nu,
\end{equation}
with $\phi = (\phip, \phiv)$, where we introduce the frequency functions
\begin{align}
\lambda &\coloneqq \frac{\partial \mathcal{Z}}{\partial I_\hr}(\bI) = \lambdaL + O(\bI) = \frac{\partial \mathcal{Z}}{\partial I_\hr}(\bI(0)), \label{eq:lambda} \\
\bnu &\coloneqq \frac{\partial \mathcal{Z}}{\partial \bJ}(\bI) = \nabla_{\bJ} \mathcal{Z}(\bI) = \bnuL + O(\bI) = \nabla_{\bJ} \mathcal{Z}(\bI(0)). \label{eq:nu}
\end{align}

From the explicit expression~\eqref{eq:flow_NF}, the local center manifold of $L_1$ in $U$ is given by
\[
\NHIM = W_{\mathrm{loc}}^{\cc} = \left\{\bX = (x=0, y=0, \bJ, \bphi)\right\} = \{(0,0)\} \times [0, I^{\max}] \times \T^2,\]
which is a 4D NHIM. The dynamics restricted to $\NHIM$ are governed by $\dot\bJ = 0$, $\dot\bphi = \bnu$, where $\nu = \nu(0, I)$, yielding $\Phi_t(\bX) = \left(0, 0, \bJ, \phi + t\nu\right)$.

When both components of $\bJ=(\Ip,\Iv)$ are positive, the dynamics consists of a rotation of the angles $\phi=(\phip,\phiv)$ along a 2D torus with frequencies $\nu=(\nup(0,\bJ),\nuv(0,\bJ))$. This torus degenerates into
the libration point $L_{1}$ when $\Ip=\Iv=0$,
a planar \emph{Lyapunov periodic orbit} with frequency $\nup=\nup(0,\Ip,0)$ when $\Ip>0$ and $\Iv=0$, and
a vertical \emph{Lyapunov periodic orbit} with frequency $\nuv=\nuv(0,0,\Iv)$ when $\Ip=0$ and $\Iv>0$.

Each point $\bX = (0, 0, \bJ, \bphi) \in \NHIM$ has associated 1D \emph{local stable and unstable fibers} in the domain $U$ given in~\eqref{eq:BNFcoordinates},
\begin{align*}
W_{\mathrm{loc}}^\st(\bX) &= \left\{\bZ = (0, y, \bJ, \bphi) : |y| \leq \delta\right\}, \\
W_{\mathrm{loc}}^\un(\bX) &= \left\{\bZ = (x, 0, \bJ, \bphi) : |x| \leq \delta\right\},
\end{align*}
which extend outside $U$ under the backward and forward flows, respectively, to form the global stable and unstable fibers $W^\st(\bX)$ and $W^\un(\bX)$. Their unions over $\bX \in \NHIM$ form the 5D stable and unstable \emph{invariant manifolds} of $\NHIM$:
\[
W^\st(\NHIM) = \bigcup_{\bX \in \NHIM} W^\st(\bX), \qquad
W^\un(\NHIM) = \bigcup_{\bX \in \NHIM} W^\un(\bX).
\]

Inside $W_{\mathrm{loc}}^\st(\NHIM)$ (defined by $x = 0$), the dynamics are governed by $\dot y = -\lambda y$, $\dot I = 0$, $\dot\bphi = \bnu$, with $\lambda = \lambda(0, I)$ and $\nu = \nu(0, I)$, giving $\Phi_t(\bZ) = \left(0, \ee^{-\lambda t}y, \bJ, \phi + t\nu\right)$ for $\bZ = (0, y, \bJ, \bphi) \in W_{\mathrm{loc}}^\st(\NHIM)$. Analogously, inside $W_{\mathrm{loc}}^\un(\NHIM)$ (defined by $y = 0$), the dynamics are governed by $\dot x = \lambda x$, $\dot I = 0$, $\dot\bphi = \bnu$, giving $\Phi_t(\bZ) = \left(\ee^{\lambda t} x, 0, \bJ, \phi + t\nu\right)$ for $\bZ = (x, 0, \bJ, \bphi) \in W_{\mathrm{loc}}^\un(\NHIM)$.

\begin{figure}[ht]
\centering
\includegraphics[width=0.9\textwidth]{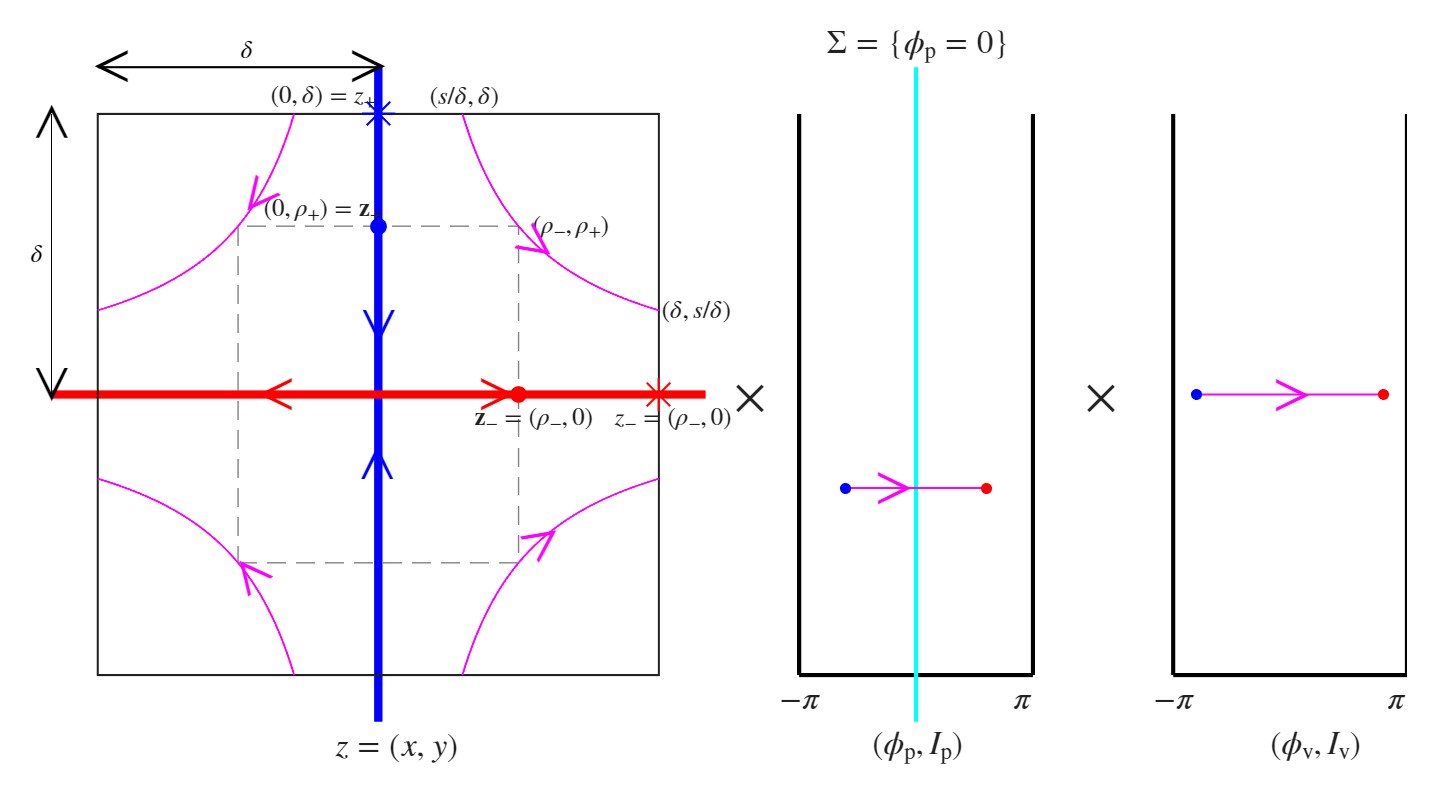}
\caption{Local geometry in $U$: $\bZ_+ = (0, \delta, \bJ_+, \bphi_+)$, $\bK_+ = (s/\delta, \delta, \bJ, \bphi_+)$, $\bZ_- = (\delta, 0, \bJ_-, \bphi_-)$, $\bK_- = (\delta, s/\delta, \bJ, \bphi_-)$, $\bz_+ = (\mathbf{z}_+, \bJ, \bphi) = (0, \rho_+, \bJ, \phi)$, $\bz_- = (\mathbf{z}_-, \bJ, \bphi) = (\rho_-, 0, \bJ, \phi)$, and $\bk = (\rho_-, \rho_+, \bJ, \bphi)$. In this illustration, the trajectory from $\bK_+$ to $\bK_-$ crosses the section $\SecLocal = \{\phi_\pr = 0\}$ only once, so $\bk = \bk_+ = \bk_-$.}
\label{fig:NearbyTrajectories}
\end{figure}

\begin{defn}[Local Poincaré sections]
We define the \emph{incoming boundary} of $U$ by
\[
\SecPlus \coloneqq \left\{\bK = (x, y, \bJ, \bphi) \in \partial U : y = \pm\delta\right\},
\]
and the \emph{outgoing boundary} by
\[
\SecMinus \coloneqq \left\{\bK = (x, y, \bJ, \bphi) \in \partial U : x = \pm\delta\right\}.
\]
We also define the local cross-section
\[
\SecLocal \coloneqq \left\{\bK = (x, y, \bJ, \bphi) \in U : \phi_\pr = 0\right\}.
\]
\end{defn}

Consider now a general point $\bK = (x, y, \bJ, \bphi) \in U$ outside the local stable and unstable manifolds $W_{\mathrm{loc}}^{\st,\un}(\NHIM)$, so that $xy=s \neq 0$. Inside $U$, the flow is given by $\Phi_t(\bK) = \left(\ee^{\lambda t} x, \ee^{-\lambda t} y, \bJ, \bphi + t\bnu\right)$, confirming that both $I_{\hr} = xy$ and $\bJ$ are conserved. For $s = xy \neq 0$, the domain $U$ is stratified into zones according to the number of times trajectories intersect $\SecLocal$. To avoid tracking sign combinations throughout, we present explicit formulas primarily in the first quadrant $(x > 0, y > 0)$; the expressions in the remaining three quadrants are analogous.

The trajectory $\Phi_t(\bK)$ traverses $U$ from the incoming boundary to the outgoing boundary (see Figure~\ref{fig:NearbyTrajectories}): it enters at $\bK_+ = (s/\delta, \delta, \bJ, \bphi_+) \in \SecPlus$, passes through $\bK$, and exits at $\bK_- = (\delta, s/\delta, \bJ, \bphi_-) \in \SecMinus$. The entry and exit angles are related by $\bphi_- = \bphi_+ + \Tint \bnu$, where $\bnu = \bnu(s, \bJ)$, and the \emph{internal transit time} $\Tint$ associated with the Poincaré map $\SecPlus \to \SecMinus$ is
\[
\Tint = \Tint(\delta, s, \bJ) = \frac{1}{\lambda(s, \bJ)} \ln\frac{\delta^2}{s} = \frac{1}{\lambdaL} \ln\frac{\delta^2}{s} \left(1 + O(s, \bJ)\right).
\]

Finally, let $\bZ_- \in W^\un(\NHIM)$ and $\bZ_+ \in W^\st(\NHIM)$ be two points on the outgoing and incoming boundaries of $U$, respectively, given in coordinates by
\begin{align*}
\bZ_- &= (\delta, 0, \bJ_-, \bphi_-) \in \SecMinus \subset \partial U, \\
\bZ_+ &= (0, \delta, \bJ_+, \bphi_+) \in \SecPlus \subset \partial U,
\end{align*}
where for simplicity we take $x = y = \delta > 0$ (the cases $x = -\delta$ or $y = -\delta$ are analogous). The coordinates $(\bJ_-, \bphi_-)$ and $(\bJ_+, \bphi_+)$ parameterize $\bZ_-$ and $\bZ_+$ and serve as shooting parameters in the homoclinic boundary-value problem below.

\section{Two-round homoclinic connections and transition maps}
\label{sec:homoclinics}

To compute homoclinic connections numerically, we integrate the trajectory starting at $\bZ_- \in \SecMinus$ forward in time until it intersects an exterior Poincaré section $\SecGlobal$ (chosen as $Y = 0$, $\dot{Y} < 0$; see~\cite{DelshamsGR13} for details) at $\bzeta_- = \flow_{T_-}(\bZ_-)$. Similarly, we integrate the trajectory starting at $\bZ_+ \in \SecPlus$ backward in time until it intersects $\SecGlobal$ at $\bzeta_+ = \flow_{-T_+}(\bZ_+)$ (equivalently, $\bzeta_+ = \flow_{T_+}(\bZ_+)$ if $T_+$ denotes the signed integration time). Using a Newton-like iterative scheme, we adjust $(\bJ_-, \bphi_-)$ and $(\bJ_+, \bphi_+)$ until the matching condition $\bzeta_+ = \bzeta_- = \bzeta$ is satisfied.

The resulting orbit segment $[\bZ_-, \bZ_+]$ is a finite-time homoclinic excursion of exterior duration $\Text = T_- + T_+$ (with $T_\pm > 0$). The exterior Poincaré map $\Pext = \flow_{T_+} \circ \flow_{T_-} \colon \SecMinus \to \SecPlus$ maps $\bZ_-$ to $\bZ_+$, where $T_\pm = T_\pm(\bzeta)$ are smooth functions on $\SecGlobal$.

Homoclinic intersections occurring at the ``first cut'' of the invariant manifolds with $\SecGlobal$ are known as \emph{primary} or \emph{1-round homoclinic} trajectories, as they correspond to solutions that complete a single revolution around the Earth before returning to the neighborhood $U$~\eqref{eq:BNFcoordinates} of $L_{1}$. In this work, we focus on \emph{secondary} or \emph{2-round homoclinic} trajectories, for which the exterior Poincaré map $\Pext$ is associated with solutions completing two revolutions around the Earth before returning to $U$; see Figures~\ref{fig:homocl_orbits_lyap_1round} and~\ref{fig:homocl_orbits_lyap_2rounds} for an illustration of both classes of trajectories.

Let $\bzeta \in \SecGlobal$ lie on a homoclinic segment $[\bZ_-, \bZ_+]$. By construction, $\bZ_+ \in W^{\st}(\bX_+)$ with $\bX_+ = (0, 0, \bJ_+, \bphi_+) \in \NHIM$. Using the BNF flow~\eqref{eq:flow_NF} with $\lambda = \lambda(0, \bJ_+) > 0$ and $\bnu = \nu(0, \bJ_+)$ from~\eqref{eq:lambda}--\eqref{eq:nu}, we have
\begin{align*}
\Phi_{t}(\bZ_{+}) &= \bigl(0, \ee^{-t\lambda}\delta, \bJ_{+}, \bphi_+ + t\bnu\bigr), \\
\Phi_{t}(\bX_{+}) &= \bigl(0, 0, \bJ_{+}, \bphi_+ + t\bnu\bigr),
\end{align*}
so their difference decays exponentially:
\[
\Phi_{t}(\bZ_{+}) - \Phi_{t}(\bX_+) = \bigl(0, \ee^{-t\lambda}\delta, \mathbf{0}, \mathbf{0}\bigr) \longrightarrow \mathbf{0} \quad \text{as } t \to \infty.
\]
Consequently, in BNF coordinates, the \emph{forward wave map} $\Omega_+$~\cite{DelshamsLS06a} reduces to the canonical projection onto $\NHIM$:
\[
\Omega_+ \colon \bZ_{+} = (0, \delta, \bJ_{+}, \bphi_{+}) \in W_{\mathrm{loc}}^\st(\NHIM) \longmapsto \bX_+ = (0, 0, \bJ_{+}, \bphi_{+}) \in \NHIM.
\]
Dynamically, $\Omega_+$ assigns to each $\bZ_+$ its future asymptotic phase $\bX_+$ on $\NHIM$, with which it synchronizes in forward time. Accordingly, the stable fiber $W^{\st}(\bX_+)$ is also known as the \emph{stable isochrone manifold} of $\bX_+$~\cite{Guckenheimer74}.

Analogously, $\bZ_- \in W^{\un}(\bX_-)$ with $\bX_- = (0, 0, \bJ_-, \bphi_-) \in \NHIM$, so the \emph{backward wave map} $\Omega_-$ is likewise the canonical projection onto $\NHIM$:
\[
\Omega_- \colon \bZ_{-} = (\delta, 0, \bJ_{-}, \bphi_{-}) \in W_{\mathrm{loc}}^\un(\NHIM) \longmapsto \bX_- = (0, 0, \bJ_{-}, \bphi_{-}) \in \NHIM.
\]

\subsection{The 4D transition map}
\label{sec:4DTransitionMap}

The \emph{transition map} $\TM \colon \NHIM \to \NHIM$, $\bX_+ = \TM(\bX_-)$, is defined by composing the exterior Poincaré map $\Pext = \flow_{T_+} \circ \flow_{T_-}$ with the local wave maps $\Omega_\pm$:
\begin{align*}
\bX_{-} = (0, 0, \bJ_{-}, \bphi_{-}) &\xmapsto{\Omega_-^{-1}} \bZ_{-} = (\delta, 0, \bJ_{-}, \bphi_{-}) \\
&\xmapsto{\Pext} \bZ_{+} = (0, \delta, \bJ_{+}, \bphi_{+}) \xmapsto{\Omega_+} \bX_{+} = (0, 0, \bJ_{+}, \bphi_{+}),
\end{align*}
or, in action--angle coordinates on $\NHIM$,
\[
\bX_{-} = (\bJ_{-}, \bphi_{-}) \longmapsto \bX_{+} = (\bJ_{+}, \bphi_{+}).
\]

\begin{rem}
The transition map depends on the size $\delta$ of the BNF neighborhood $U$, i.e., $\TM = \TM_\delta$.
\end{rem}

\begin{rem}
The standard way to encode the dynamics outside $\NHIM$ is via the \emph{scattering map}~\cite{DelshamsLS00}, which maps the asymptotic past of a homoclinic point on $\NHIM$ to its asymptotic future. Here, we use the \emph{transition map}~\cite{DelshamsGR13}, which maps the wave-map projection onto $\NHIM$ of the initial point $\bZ_- \in \SecMinus$ of a homoclinic segment to that of its final point $\bZ_+ \in \SecPlus$. Although the two maps are related through the inner flow on $\NHIM$, the transition map is directly computable via numerical integration, whereas computing the scattering map additionally requires tracking the inner dynamics over the exterior transit times $T_\pm$. Accordingly, we adopt the transition map as our primary tool throughout this work, as in~\cite{AndersonDGR26}.
\end{rem}

\begin{prop}[\cite{DelshamsGR13}]
The transition map $\TM$ is an (exact) \emph{symplectic map}; that is, it preserves the canonical symplectic form $\mathrm{d}\bJ \wedge \mathrm{d}\bphi \coloneqq \mathrm{d}\Ip \wedge \mathrm{d}\phip + \mathrm{d}\Iv \wedge \mathrm{d}\phiv$ on the symplectic manifold $\NHIM$.
\end{prop}

\subsection{The reduced NHIM}

The Hamiltonian system conserves the energy $H$, which corresponds to $\mathcal{Z}$ in BNF coordinates when the remainder $\mathcal{R}$ is neglected. On a fixed energy surface $H \circ \nftrans = h > \hL$ (corresponding to Jacobi constant $c = -2h < c_1$), the planar action $\Ip$ can be expressed implicitly as a function of $\Is$, $\Iv$, and $h$:
\[
\Ip = \frac{h - \hL - \lambda^0 \Is - \nuvL \Iv}{\nupL} + O_2(\Is, \Iv) =: \Fh(\Is, \Iv).
\]
The resulting 3D NHIM on the energy level $H = h$ is $\NHIMh = \NHIM \cap \{H \circ \nftrans = h\}$, parameterized by $(\Iv \in [0, \Iv^{\max}],\, \phip \in \T,\, \phiv \in \T)$. Restricting further to the local Poincaré section
\[
\SecLocal \coloneqq \bigl\{(x, y, \bJ, \bphi) \in U : \phip = 0\bigr\},
\]
which acts as a global section within $U$, we obtain the 2D reduced NHIM
\[
\NHIMhred = \NHIMh \cap \SecLocal = \bigl\{ \bx = (0, 0, \bJ, \bphi) : \Ip = \Fh(0, \Iv),\ \phip = 0,\ \Iv \in [0, \Iv^{\max}],\ \phiv \in \T \bigr\},
\]
parameterized by the vertical action--angle coordinates $(\Iv, \phiv)$. At the energy level $h = -1.50044$ ($c = 3.00088$), the vertical action spans $\Iv \in [0, \Iv^{\max}]$ with $\Iv^{\max} = 0.052$.

In terms of the rescaled vertical action $J = 10^{3}\Iv \in [0, 52]$ used in Section~\ref{subsec:Semi-analytical_transition_maps}---with the corresponding angular variable $\phiv$ denoted simply by $\phi$---the endpoint $J = 0$ corresponds to the planar Lyapunov periodic orbit $\pPO$, $J = J_{\max} = 52$ corresponds to the vertical Lyapunov periodic orbit $\vPO$, and intermediate values $J \in (0, 52)$ correspond to 2D invariant tori $T_{J}$ of increasing vertical amplitude. The inner dynamics on $\NHIMhred$ are governed by the \emph{inner map}, defined as the first-return Poincaré map $\iM \colon \NHIMhred \to \NHIMhred$, which takes the integrable twist form $\iM(\Iv, \phiv) = \bigl(\Iv, \phiv + \omega(\Iv)\bigr)$, or more compactly in the $(J, \phi)$ coordinates,
\begin{equation}
\label{eq:inner map}
\iM(J, \phi) = \bigl(J, \phi + \omega(J)\bigr).
\end{equation}

\subsection{The reduced transition map}
\label{sec:reduced_TM}

We now derive the 2D \emph{reduced transition map} $\tM \colon \NHIMhred \to \NHIMhred$. Recall that $\bZ_\pm \in \SecPlusMinus$ satisfy $\bZ_\pm \in W^{\st/\un}(\bX_\pm)$ with $\bX_\pm = (0, 0, \bJ_\pm, \bphi_\pm) \in \NHIM$. Let $\tT_\pm = T_\pm + t_\pm \geq T_\pm$ denote the first times at which the forward and backward trajectories from a homoclinic point $\bzeta \in \SecGlobal$ intersect the section $\SecLocal = \{\phip = 0\}$ inside $U$. Equivalently, $t_+, t_- > 0$ are the local transit times from $\bZ_\pm \in \SecPlusMinus$ to $\SecLocal$.

Define the corresponding intersection points on $\SecLocal$ (see Figure~\ref{fig:NearbyTrajectories}):
\begin{align*}
\bz_+ &= \flow_{t_+}(\bZ_+) = \bigl(0, \rho_+, \bJ_+, \tbphi_+\bigr) \coloneqq \bigl(0, \ee^{-t_+\lambda}\delta, \bJ_+, \bphi_+ + t_+\bnu\bigr) \in \SecLocal, \\
\bz_- &= \flow_{-t_-}(\bZ_-) = \bigl(\rho_-, 0, \bJ_-, \tbphi_-\bigr) \coloneqq \bigl(\ee^{-t_-\lambda}\delta, 0, \bJ_-, \bphi_- - t_-\bnu\bigr) \in \SecLocal.
\end{align*}
Note that $\bz_\pm$ lie in the reduced energy space $\redSpace$; that is, their planar angles and actions satisfy $\tbphi_{\mathrm{p},\pm} = 0$ and $\bJ_{\mathrm{p},\pm} = \Fh(0, \bJ_{\mathrm{v},\pm})$.

By the invariance of the stable and unstable fibers under the flow, we have $\bz_+ \in W^{\st}(\bx_+)$ and $\bz_- \in W^{\un}(\bx_-)$, where
\begin{align}\label{eq:full_TM_to_reduced_TM}
\bx_+ &= \flow_{t_+}(\bX_+) = \bigl(0, 0, \bJ_+, \tbphi_+\bigr) = \bigl(0, 0, \bJ_+, \bphi_+ + t_+\bnu\bigr) \in \NHIMhred, \nonumber \\
\bx_- &= \flow_{-t_-}(\bX_-) = \bigl(0, 0, \bJ_-, \tbphi_-\bigr) = \bigl(0, 0, \bJ_-, \bphi_- - t_-\bnu\bigr) \in \NHIMhred,
\end{align}
which again satisfy $\tbphi_{\mathrm{p},\pm} = 0$ and $\bJ_{\mathrm{p},\pm} = \Fh(0, \bJ_{\mathrm{v},\pm})$.

Thus, for the discrete return system on $\SecLocal$, the wave maps in BNF coordinates are again the canonical projections onto $\NHIMhred$, and the \emph{reduced transition map} $\tM \colon \NHIMhred \to \NHIMhred$, $\bx_+ = \tM(\bx_-)$, is given in $(\Iv, \phiv)$ coordinates by
\[
\bx_- = (I_{\vr,-}, \tbphi_{\mathrm{v},-}) \longmapsto \bx_+ = (I_{\vr,+}, \tbphi_{\mathrm{v},+}).
\]

\begin{prop}[\cite{DelshamsGR13}]
The reduced transition map $\tM \colon (I_{\vr,-}, \tbphi_{\mathrm{v},-}) \mapsto (I_{\vr,+}, \tbphi_{\mathrm{v},+})$ is an (exact) \emph{symplectic map}, preserving the symplectic form $\mathrm{d}\Iv \wedge \mathrm{d}\phiv$ on $\NHIMhred$. Consequently, there exists (at least locally) a \emph{generating function} $\mathcal{L}(I_{\vr,-}, \tbphi_{\mathrm{v},+})$ such that
\[
I_{\vr,+} = \partial_{\tbphi_{\mathrm{v},+}} \mathcal{L}(I_{\vr,-}, \tbphi_{\mathrm{v},+}), \qquad
\tbphi_{\mathrm{v},-} = \partial_{I_{\vr,-}} \mathcal{L}(I_{\vr,-}, \tbphi_{\mathrm{v},+}).
\]
\end{prop}

\begin{rem}[Notation change]
Beginning in Section~\ref{subsec:Semi-analytical_transition_maps}, on the reduced NHIM $\NHIMhred$, we rescale the vertical action variable to $J = 10^3\Iv$ and denote the corresponding angular variable $\phiv$ simply by $\phi$. In these coordinates, the reduced transition map takes the form $(J', \phi') = \tM(J, \phi)$, with
\[
J' = \partial_{\phi'} \mathcal{L}(J, \phi'), \qquad \phi = \partial_{J} \mathcal{L}(J, \phi'),
\]
for a generating function $\mathcal{L}(J, \phi')$.
\end{rem}

\section{Guiding orbits and shadowing}
\label{sec:shadowing}

\subsection{Pseudo-trajectories and shadowing trajectories}

On the reduced NHIM $\NHIMhred$, we now have a family of discrete maps: the inner map $\iM$ together with one or more reduced transition maps $\tM_1, \dots, \tM_L$. To construct trajectories exhibiting large vertical drift, we introduce three core dynamical objects~\cite{AndersonDGR26}:
\begin{itemize}
    \item A \emph{guiding orbit} is a trajectory of the Iterated Function System (IFS) generated by the inner map and the reduced transition maps.
    \item A \emph{pseudo-trajectory} is a sequence of homoclinic and inner segments of the Hamiltonian flow $\flow_t$ that form an almost-continuous trajectory.
    \item A \emph{shadowing trajectory} is a \emph{true} trajectory of the flow $\flow_t$ that remains uniformly close to a given pseudo-trajectory.
\end{itemize}
Illustrative examples of a guiding orbit and a shadowing trajectory are shown in Figure~\ref{fig:diffusion_shortest_path} and Figures~\ref{fig:drift-trajectory} and \ref{fig:pseudo_orbit_refined}.

We focus on guiding orbits that minimize the total drift time (for $\delta = 0.001$). Our main Theorem~\ref{thm:main} establishes that these time-minimizing guiding orbits are shadowed by true trajectories of the SR3BP.

Because transition maps encode segments of homoclinic excursions to $\NHIMhred$, the points $\bx_i$ of a guiding orbit do not themselves lie on a true trajectory of the original flow. Instead, to each guiding orbit we associate a \emph{sequence of $\NHIMh$-homoclinic segments} such that consecutive homoclinic segments synchronize asymptotically in the following sense. For any homoclinic point $\bzeta \in W^\un(\NHIM) \cap W^\st(\NHIM)$, there exist:
\begin{itemize}
    \item unique times $T_\pm > 0$ such that $\bZ_\pm = \Phi_{\pm T_\pm}(\bzeta) \in \SecPlusMinus \subset \partial U$, and
    \item unique times $\tT_\pm = T_\pm + t_\pm$ with $t_\pm > 0$ such that $\bz_\pm = \Phi_{\pm \tT_\pm}(\bzeta) \in \redSpace$ has zero planar angle, i.e., $\tbphi_{\mathrm{p},\pm} = 0$.
\end{itemize}

\begin{rem}
The boundary points $\bZ_\pm$ and the reduced section points $\bz_\pm$ are directly related by the local BNF flow via $\bz_\pm = \Phi_{\pm t_\pm}(\bZ_\pm)$.
\end{rem}

\section{Two-round transition maps in the SR3BP}
\label{sec:Two-round}
In the previous paper~\cite{DelshamsGR16}, we already computed the NHIM $\NHIMh$ around $L_1$ and its associated hyperbolic (stable/unstable) invariant manifolds $W^{\un/\st}(\NHIMh)$. Now, the hyperbolic manifolds are integrated until they cut the section $\SecGlobal$ twice, giving rise to 2-round homoclinic connections, i.e.,  homoclinic trajectories that go around the Earth twice.

In this section, we show that these homoclinic intersections are organized into four global homoclinic channels, giving rise to four new transition maps. 
Compared with the 1-round case, the 2-round homoclinic channels are larger, and thus the 2-round transition maps are defined on a larger domain.
Then we approximate (both numerically and semi-analytically) each of these 2-round transition maps. Compared with the 1-round case, the 2-round transition maps allow for larger jumps in the vertical amplitude.


\subsection{Normally Hyperbolic Invariant Manifold}
\label{subsec:NHIM}
For ease of comparison, we used the same energy value $h=-1.50044$ as in the previous paper. We recall that this value is chosen after the appearance of the equilibrium point $L_1$ ($h_1=-1.50045$), but before the appearance of halo orbits ($h_\text{halo}= -1.50041$). 

Since $h$ is close to $h_1$, the dynamics around $L_1$ is almost integrable. Thus, the Birkhoff normal form provides a good approximation to the local dynamics.
In~\cite{AndersonDGR26}, it is shown that the \emph{domain of validity} of the BNF for the energy level $h$ can be taken as
\[ U = \left\{ (x,y,\bJ,\bphi)  : (x,y)\in [0,\delta]^2, \  \bJ\in[0,\bJ^{\max}], \  \phi\in \T^2 \right\}, \qquad \textrm{with } \delta=0.1.\]
That is, the neighborhood $U$ can be extended along the hyperbolic directions up to $\delta=0.1$ without significantly affecting the \emph{BNF orbit error}, which remains smaller than $3\times 10^{-7}$.

\begin{figure}\scriptsize
	\centering
	\scalebox{1.1}{\input{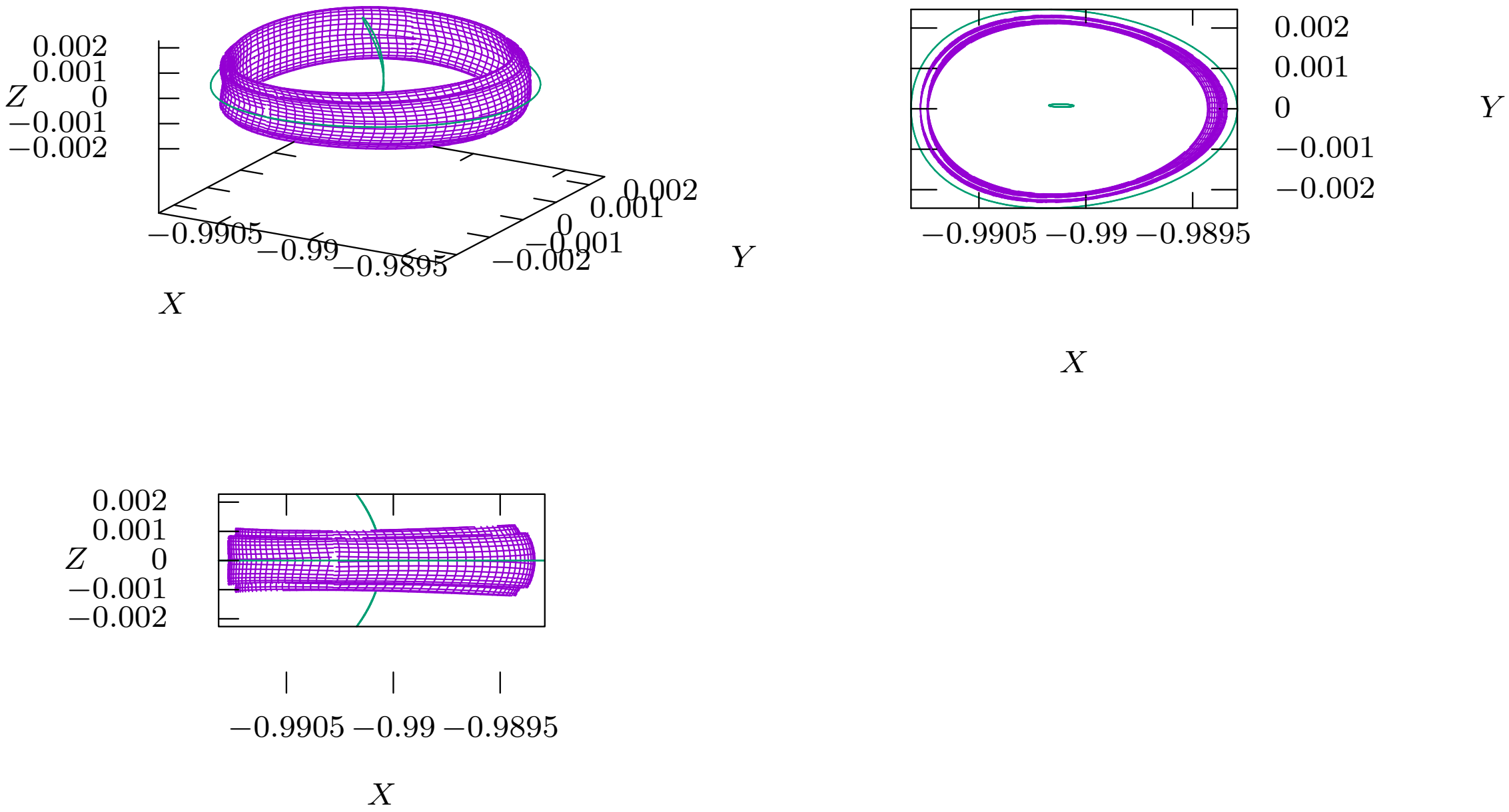}}
	\caption{Some tori in the NHIM $\NHIMc$. The endpoints of the family are the planar and vertical Lyapunov orbits (shown in green). In between, there is a continuous family of 2D tori of increasing vertical amplitude $J$. For simplicity, only two tori are shown: $J=7$ and $J=12$. 
    } 
	\label{fig:centermfld}
\end{figure}

In the BNF approximation, the NHIM $\NHIMh$ consists of a continuous family of 2-dimensional tori around $L_1$ parametrized by the vertical action $\Iv$. The vertical action increases along the family from $\Iv = 0$ to $\Iv=\Iv^{\max} = 0.052$. 
It is convenient to rescale the vertical action, so we introduce $J=10^3 \Iv \in [0,52]$, so that
\begin{itemize}
    \item $J=0$ corresponds to the planar Lyapunov periodic orbit $\pPO$ in this energy level.
    \item $J=J_\text{max}=52$ corresponds to the vertical Lyapunov periodic orbit $\vPO$ in this energy level.
    \item $J\in (0,J^{\max})$ corresponds to a 2-dimensional invariant torus $\torus_J$ located between $\pPO$ and $\vPO$ in configuration space.
\end{itemize}
See Figure~\ref{fig:centermfld}.

\subsection{Homoclinic connections}
\label{subsec:Homoclinic connections}
First, we explore the homoclinic trajectories to the planar Lyapunov p.o. $\pPO$. If these exist, homoclinic trajectories to nearby tori are expected to be found as well. We fix the surface of section $\SecGlobal=\{(X,Y,Z,\dot X, \dot Y, \dot Z)  : Y=0,\ \dot Y<0\}$.

\begin{figure}
    \centering
	\scalebox{1.0}{\input{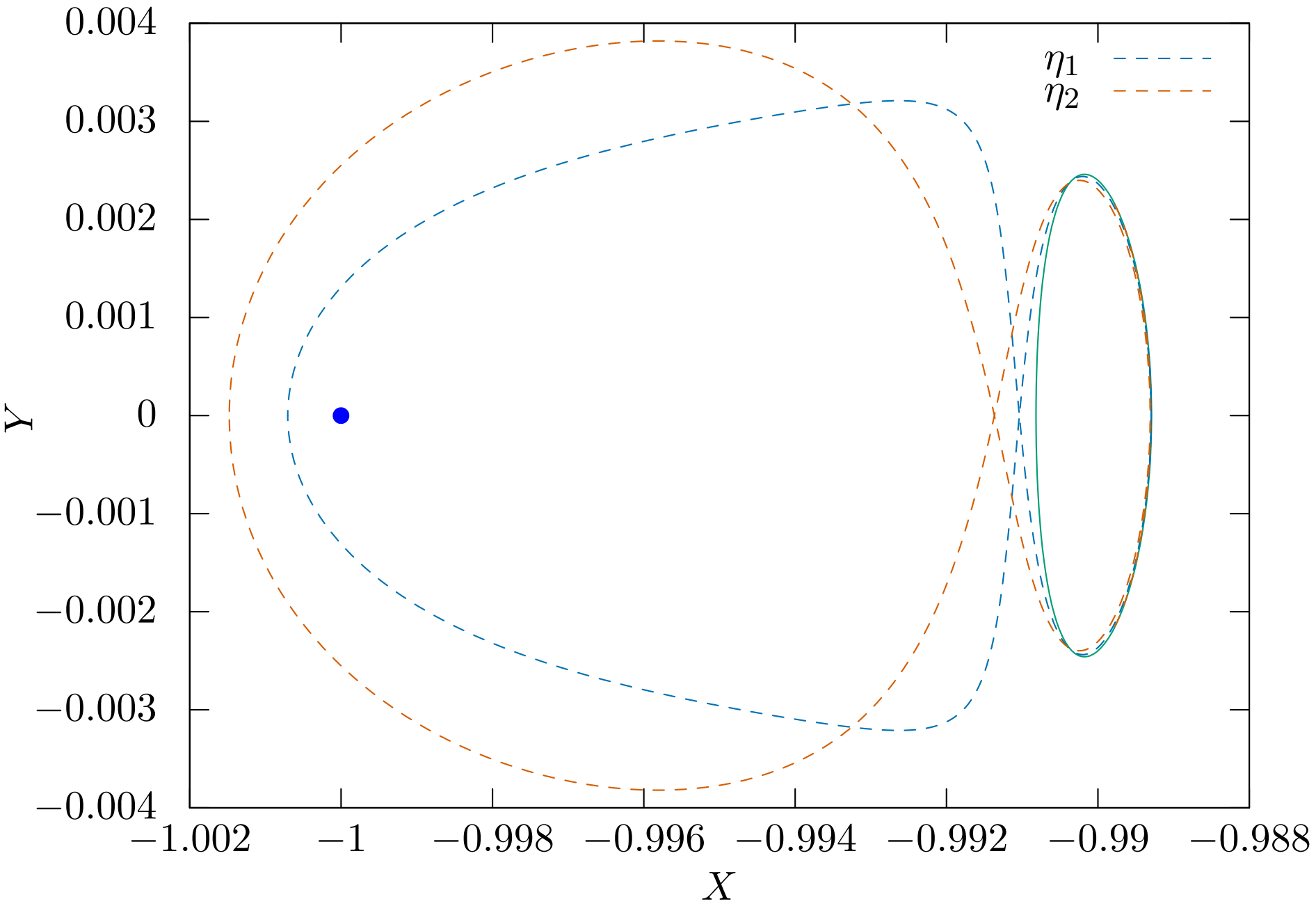}}
	\caption{Planar Lyapunov p.o. (green solid line), and its `1-round' homoclinics $\HO_1, \HO_2$ (dashed). Both homoclinics travel around the Earth once (located at $X=-1+\mu$).}
	\label{fig:homocl_orbits_lyap_1round}
\end{figure}

In the previous paper~\cite{DelshamsGR16}, we considered the \textbf{first cut} of the manifolds $W^{\st}(\pPO)$, $W^{\un}(\pPO)$ with the section $\SecGlobal$, which we denote $W^{\st}_1(\pPO)$, $W^{\un}_1(\pPO)$. Then we computed the intersection $W^{\st}_1(\pPO) \cap W^{\un}_1(\pPO)$ of these two manifolds, which consists of 2 homoclinic points. Each of them gives rise to a homoclinic trajectory $\HO_1, \HO_2$ when integrated by the flow. See Figure~\ref{fig:homocl_orbits_lyap_1round}.

\begin{figure}
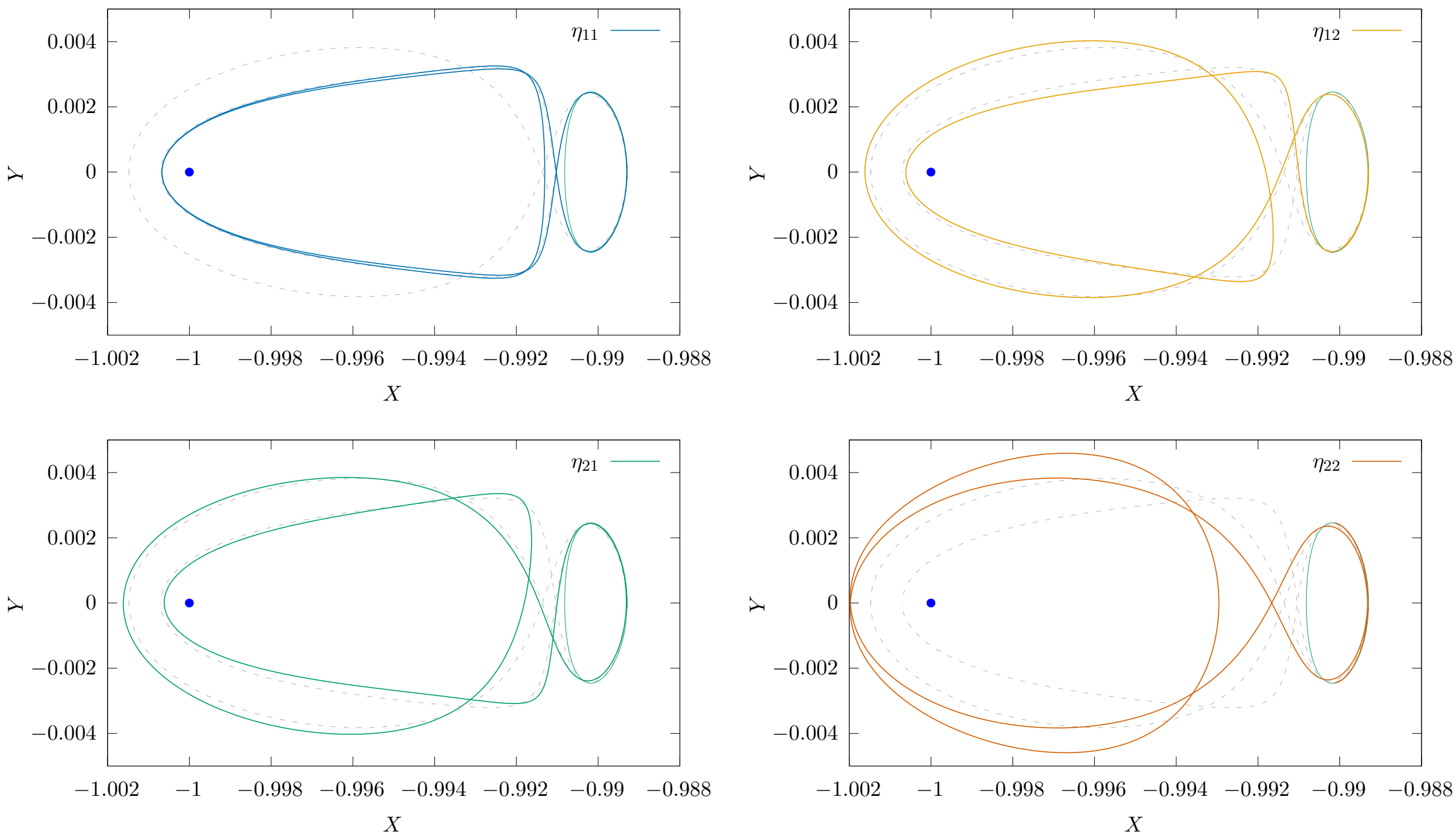

\begin{subfigure}{0.49\textwidth}
    \centering
	\resizebox{\linewidth}{!}{\input{figs/homocl_orbit11_lyap}}
\end{subfigure}
\hfill
\begin{subfigure}{0.49\textwidth}
    \centering
	\resizebox{\linewidth}{!}{\input{figs/homocl_orbit12_lyap}}
\end{subfigure}
~
\begin{subfigure}{0.49\textwidth}
    \centering
	\resizebox{\linewidth}{!}{\input{figs/homocl_orbit21_lyap}}
\end{subfigure}
\hfill
\begin{subfigure}{0.49\textwidth}
    \centering
	\resizebox{\linewidth}{!}{\input{figs/homocl_orbit22_lyap}}
\end{subfigure}
\caption{Planar Lyapunov p.o. and its 2-round homoclinics $\HO_{11}, \HO_{12}, \HO_{21}, \HO_{22}$. For comparison, 1-round homoclinics are also shown (grayed out).}
\label{fig:homocl_orbits_lyap_2rounds}
\end{figure}

Consider now the \textbf{second cut} of the manifolds with the section, which we denote $W^{\st}_2(\pPO)$, $W^{\un}_2(\pPO)$. The intersection $W^{\st}_2(\pPO) \cap W^{\un}_2(\pPO)$ consists of 4 homoclinic points, which give rise to 4 homoclinic trajectories. 
Figure~\ref{fig:homocl_orbits_lyap_2rounds} compares these 2-round homoclinic trajectories with the 1-round homoclinic trajectories obtained previously.

Notice that 2-round homoclinic trajectories $\HO_{ij}$ can be seen as a composition of 1-round homoclinic trajectories $\HO_i, \HO_j$, in the following sense: $\HO_{ij}$ closely follows $\HO_i$ during the first round and $\HO_j$ during the second round. Our notation $\HO_{ij}$ reflects this fact.

As shown next, for invariant tori near the planar Lyapunov p.o., these 4 homoclinic trajectories can be continued into 4 homoclinic channels, thus defining 4 transition maps.

The global set of homoclinic connections to the NHIM $\NHIMh$ is approximated using the following strategy.

\begin{rem}
    In contrast to~\cite{BarcelonaHaroMondelo24}, we do not need to compute the global set of homoclinic connections in a very fine mesh. We compute it numerically on a sparse mesh of tori. Later, we will approximate the transition maps using polynomial--Fourier series.
\end{rem}

\subsubsection*{Self-homoclinic trajectories}

First, we consider a sparse set of invariant tori $J=0,1,2,\dotsc,52$ in the NHIM $\NHIMh$, and compute all the (self-)homoclinic trajectories from $\torus_J$ to itself using the numerical procedure described in~\cite[Section 4]{DelshamsGR16}:
\begin{itemize}
    \item Mesh the torus $\torus_J$ using a fine mesh $\hat\torus_J$.
    \item Compute the second cut of its hyperbolic invariant manifolds with the surface of section, $W^{\un}_2(\hat \torus_J)$, $W^{\st}_2(\hat \torus_J)$.
    \item Look for approximate homoclinic trajectories, i.e., pairs of points in the mesh $(\bX_-, \bX_+)\in \hat\torus_J \times  \hat \torus_J$ such that the corresponding pair of points in the section $(\bzeta_-, \bzeta_+)\in W^{\un}_2(\hat \torus_J) \times W^{\st}_2(\hat \torus_J)$ are closer than a certain threshold.
    \item Refine the approximate homoclinic trajectories using a Newton-like procedure to obtain true homoclinic trajectories, i.e., pairs of points on the torus $(\bX_-, \bX_+)\in \torus_J \times \torus_J$ such that the corresponding pair of points in the section $(\bzeta_-, \bzeta_+)\in W^{\un}_2(\torus_J) \times W^{\st}_2(\torus_J)$ coincide. An absolute tolerance of $10^{-10}$ is used for the Newton method.
\end{itemize}

\subsubsection*{Continuation of homoclinic trajectories to nearby tori}

Given a departure torus $\torus_J$ in the set $J=0,1,2,\dotsc,52$, we vary the amplitude $J'$ of the arrival torus in small increments (of size $\Delta J'=\pm0.01$), and perform numerical continuation of the homoclinic trajectories computed in the previous step with respect to $J'$. Thus we obtain all the possible homoclinic trajectories from $\torus_J$ to $\NHIMh$.
We repeat this computation for every departure torus $J=0,1,2,\dotsc,52$.

\begin{figure}
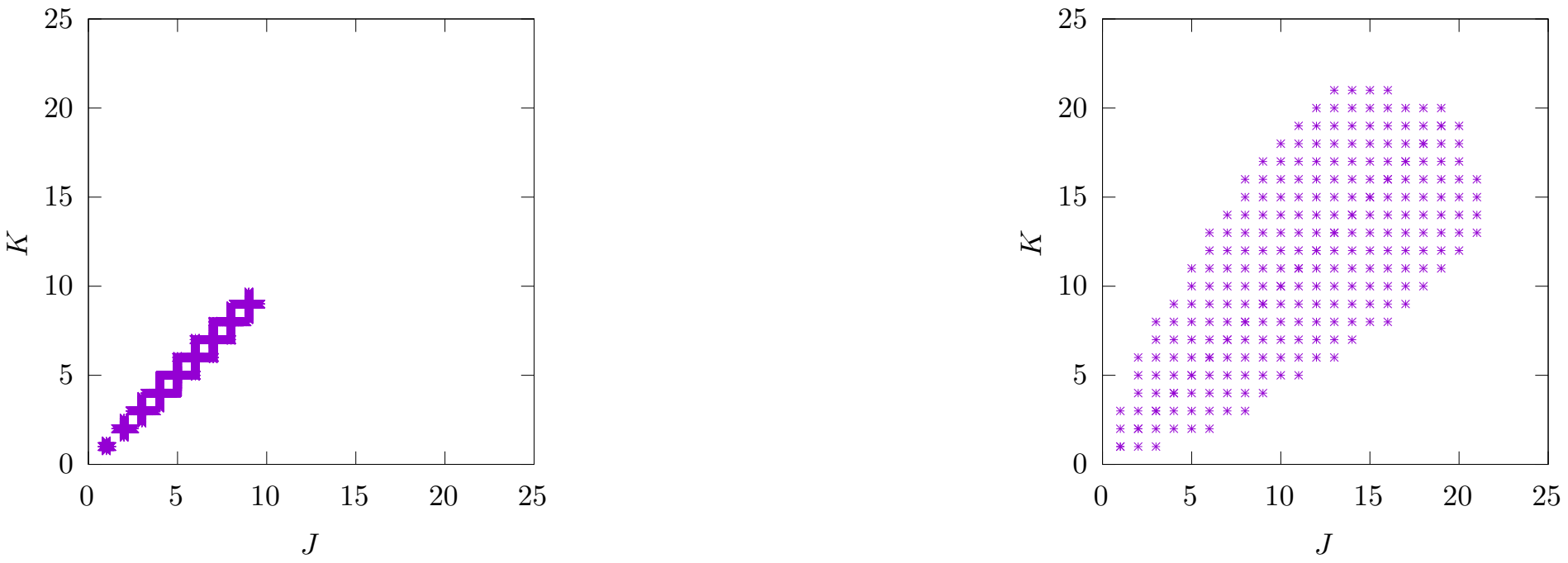

\begin{subfigure}{0.49\textwidth}
    \centering
	\resizebox{\linewidth}{!}{\input{figs/connections_1round}}
    \caption{Using 1-round homoclinics}
\end{subfigure}
\hfill
\begin{subfigure}{0.49\textwidth}
    \centering
	\resizebox{\linewidth}{!}{\input{figs/connections_2rounds}}
    \caption{Using 2-round homoclinics}
\end{subfigure}
	\caption{Connectivity map: A point $(J,J')$ indicates that the departure torus $\torus_J$ is connected to the arrival torus $\torus_{J'}$ by at least one homoclinic.}
	\label{fig:connections}
\end{figure}

As a result, we can already show which of the tori in the sparse set are connected through homoclinic trajectories. See Figure~\ref{fig:connections}. This figure clearly shows that the set of tori in $\NHIMh$ connected through 2-round homoclinic trajectories is much larger than those connected through 1-round homoclinic trajectories. The maximum potential range of vertical drift, combining multiple homoclinic connections as explained below, increases from $J\in [1,9]$ to $J\in[1,21]$.

\begin{rem}
    A similar phenomenon can be observed in~\cite[Figure 3.14]{Barcelona26thesis} for the Earth-Moon SR3BP with energy value $h=-1.585$ when studying the connectivity of tori around the equilibrium point $L_2$.
\end{rem}

\subsubsection*{Global sets of connections}

Now we summarize the global set of homoclinic connections from the above computations. Let $\depSet$ denote the \emph{departure set} of points $\bX_-\in\NHIMh$ corresponding to a connection, and $\arrSet$ the \emph{arrival set} of points $\bX_+\in\NHIMh$. 
(Notation borrowed from~\cite{BarcelonaHM26}).
Every $\bX_-\in\depSet$ is mapped to a $\bX_+\in\arrSet$ by some (locally defined) transition map $\TM\colon \depSet\to\arrSet$. 
The sets $\depSet, \arrSet$ are shown in Figure~\ref{fig:cont}. 

\begin{figure}
\footnotesize
\begin{subfigure}{\textwidth}
    \centering
	\resizebox{\linewidth}{!}{\input{figs/cont_unst}}
    \caption{Departure set $\depSet$ of points $\bX_- = (J_-,\phi_-) \in \NHIMh$ corresponding to a connection.}
    \label{fig:cont_unst}
\end{subfigure}
~
\begin{subfigure}{\textwidth}
    \centering
	\resizebox{\linewidth}{!}{\input{figs/cont_st}}
    \caption{Arrival set $\arrSet$ of points $\bX_+ = (J_+,\phi_+) \in \NHIMh$ corresponding to a connection.}
    \label{fig:cont_st}
\end{subfigure}
	\caption{Global set of homoclinic connections from $\NHIMh$ to itself for the energy level $h$. Points are color coded according to homoclinic channel: $\channel_{11}$ in blue, $\channel_{12}$ in orange, $\channel_{21}$ in green, and $\channel_{22}$ in red. Points that do not belong to any of these 4 homoclinic channels are shown in gray.}
	\label{fig:cont}
\end{figure}

Let the colored submanifolds of $\depSet$ shown in Figure~\ref{fig:cont} be denoted $\depSet_{11}$ (blue), $\depSet_{12}$ (orange), $\depSet_{21}$ (green), and $\depSet_{22}$ (red). Similarly, let the colored submanifolds of $\arrSet$ be denoted by $\arrSet_{ij}$.

Consider one of the colored submanifolds (say, the blue one).
Notice that, as the vertical amplitude $J\to 0$, the blue submanifold $\depSet_{11}$ tends to a single point $\bX_-=(J_-, \phi_{\pr,-})\in\pPO$, because all vertical phases $ \phiv\in[0,2\pi)$ are identified. Similarly, the blue submanifold $\arrSet_{11}$ tends to a single point $\bX_+=(J_+, \phi_{\pr,+})\in\pPO$.
We have verified that this particular pair $(\bX_-, \bX_+)$ corresponds to the blue homoclinic $\HO_{11}$ shown in Figure~\ref{fig:homocl_orbits_lyap_2rounds}.

In this way, one can check that each of the submanifolds $\depSet_{ij}, \arrSet_{ij}$ (blue, orange, green, red) corresponds to the planar homoclinic $\HO_{ij}$ (blue, orange, green, red).

\subsection{Numerical transition maps}\label{sec:numerical_TM}

Recall from Section~\ref{sec:reduced_TM} that the reduced transition map can be obtained from the full transition map simply by flowing the points $\bX_-$/$\bX_+$ backwards/forwards to the Poincar\'e section $\SecLocal = \{  \phip=0 \}$, to obtain $\bx_-$/$\bx_+$. See Equation~\eqref{eq:full_TM_to_reduced_TM}.

Each of the submanifolds $\depSet_{ij}$ in the departure set $\depSet$ can be transported diffeomorphically by the backward flow $\flow_{-t}$ to the section $\SecLocal$. Similarly, each of the submanifolds $\arrSet_{ij}$ in the arrival set $\arrSet$ can be transported diffeomorphically by the forward flow $\flow_t$ to the section~$\SecLocal$. Therefore, we obtain 4 reduced transition maps $\tM_{11}$, $\tM_{12}$, $\tM_{21}$, and $\tM_{22}$ defined on $\NHIMh \cap \SecLocal$.

\begin{figure}
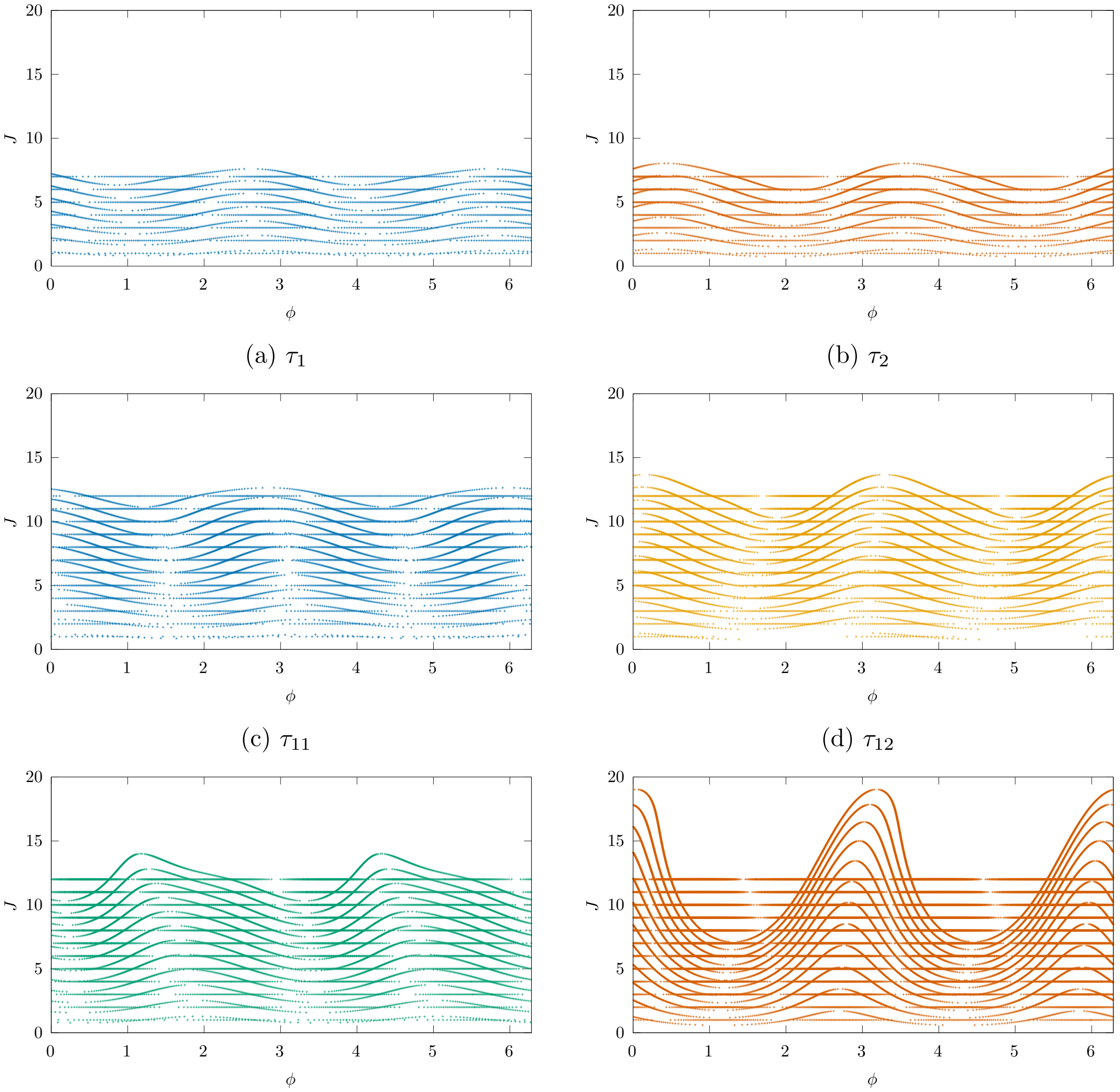

\begin{subfigure}{0.49\textwidth}
    \centering
	\resizebox{\linewidth}{!}{\input{figs/curves1}}
    \caption{$\tM_1$}
\end{subfigure}
\hfill
\begin{subfigure}{0.49\textwidth}
    \centering
	\resizebox{\linewidth}{!}{\input{figs/curves2}}
    \caption{$\tM_2$}
\end{subfigure}
~
\begin{subfigure}{0.49\textwidth}
    \centering
	\resizebox{\linewidth}{!}{\input{figs/curves11}}
    \caption{$\tM_{11}$}
\end{subfigure}
\hfill
\begin{subfigure}{0.49\textwidth}
    \centering
	\resizebox{\linewidth}{!}{\input{figs/curves12}}
    \caption{$\tM_{12}$}
\end{subfigure}
~
\begin{subfigure}{0.49\textwidth}
    \centering
	\resizebox{\linewidth}{!}{\input{figs/curves21}}
    \caption{$\tM_{21}$}
\end{subfigure}
\hfill
\begin{subfigure}{0.49\textwidth}
    \centering
	\resizebox{\linewidth}{!}{\input{figs/curves22}}
    \caption{$\tM_{22}$}
\end{subfigure}
\caption{Top row: 1-round reduced transition maps. Middle/bottom rows: 2-round reduced transition maps acting on a sparse set of tori $J=1,\dotsc,12$. A transition map maps every horizontal line $J=J_0$ to a curve that oscillates around its average value $J_0$. }
\label{fig:curves}
\end{figure}

Two-round transition maps are shown in Figure~\ref{fig:curves}, together with 1-round transition maps for comparison. We show in the same plot both the set of points $\bx_- \in \NHIMh\cap \SecLocal$ in the domain of $\tM_{ij}$ (horizontal lines) and $\bx_+\in \NHIMh\cap \SecLocal$ in the image of $\tM_{ij}$ (oscillating curves). From this figure, it is clear that all the transition maps are well-defined in a common domain: the annulus $\domain\subset \NHIMh$ given by
\[
\domain = \{ (J, \phi)\colon\ J\in[1,12] \text{ and } \phi\in[0,2\pi) \}.
\]

\begin{rem}
    The set of gray points in the departure set $\depSet$ (which have $J>12$) cannot be transported diffeomorphically by the flow to the section $\SecLocal$. Thus, we have to exclude $J>12$ from the domain $\domain$ of the transition maps.
\end{rem}

From Figure~\ref{fig:curves}, we see that the 2-round transition maps allow larger jumps in action $J$ than 1-round transition maps. In particular, it is clear that $\tM_{22}$ allows the largest jumps in action $J$ among all of them.

Of course, the results shown in Figure~\ref{fig:curves} are just a sparse numerical approximation of the transition maps. In the next section, we construct a (semi-analytical) series representation of the transition maps $\tM_{ij}$ from these data.

\subsection{Semi-analytical transition maps}
\label{subsec:Semi-analytical_transition_maps}
Let $\tM$ be any of the 2-round transition maps $\tM_{ij}$.
The symplectic map $(J',\phi')=\tM(J,\phi)$ is represented by a generating function depending on old and new variables. Specifically, we look for a generating function of the form
\[ \gf(J,\phi') = J\phi' + \Omega(J) + \gft(J,\phi'), \]
which is decomposed into its average part with respect to $\phi'$, denoted $\Omega(J)$, and its oscillatory part $\gft(J,\phi')$, which satisfies  $\int_{0}^{2\pi} \gft(J,\phi')\textrm{d}\phi'=0$.
Hence, the equations for the transition map are given (in implicit form) by
\begin{subequations} \label{eq:tm}
	\begin{align}
	\phi = \frac{\partial\gf}{\partial J}(J,\phi') &= \phi' + \omega(J) + \frac{\partial\gft}{\partial J}(J,\phi') \label{eq:tm:phi}\\
	J' = \frac{\partial\gf}{\partial\phi'}(J,\phi') &= J \hphantom{+ \omega(J)+}+ \frac{\partial\gft}{\partial\phi'}(J,\phi'), \label{eq:tm:J}
	\end{align}
\end{subequations}
where $\omega(J)=\Omega'(J)$.

Following~\cite{DelshamsGR26}, we approximate both functions $\gft(J,\phi')$ and $\omega(J)$ in Equation~\eqref{eq:tm} using finite series expansions. For $\gft(J,\phi')$ we use a polynomial--Fourier approximation
\begin{subequations} \label{eq:FP}
\begin{gather*}
\gft(J,\phi') =
-\sum_{n=1}^N \frac{B_n(J)}{n}\cos{n\phi'}
+\sum_{n=1}^N \frac{A_n(J)}{n}\sin{n\phi'}, \\ 
\textrm{with} \quad A_n(J) = \sum_{l=0}^{L} a_l^{(n)} J^l \quad \text{and} \quad
B_n(J) = \sum_{l=0}^{L} b_l^{(n)} J^l. 
\end{gather*}
\end{subequations}
For the frequency $\omega(J)$ we use a polynomial approximation
\begin{equation} \label{eq:omega_approx}
\omega(J) = \sum_{k=0}^{K} c_k J^k.
\end{equation}

Consider the numerical data set 
\[ D := \{(J,\phi,J',\phi') : (J',\phi') = \tM(J,\phi)\} \]
obtained in the previous section (see Figure~\ref{fig:curves}). 
Assume that the degree $(N,L)$ of the series~\eqref{eq:FP} has been fixed, where $N\leq 65$, $L\leq 12$.
For each torus $J=0,1,2,\dotsc,12$ in the data set, we consider the curve $J'=J'(\phi'; J)$ and compute its Fourier coefficients $A_n(J), B_n(J)$, $n=1,\dotsc,N$ using the FFT, and then fit the coefficients $a_l^{(n)}, b_l^{(n)}$, $l=0,\dotsc,L$ using least-squares approximation.

Similarly, for each torus we average its frequency $\omega(J)$, and then fit the coefficients $c_k$, $k=0,\dotsc,K$ using least-squares.

Given a test set of points withheld from the numerical data set $D$, we measure the error in the
polynomial--Fourier series~\eqref{eq:FP} as
\[ \error_J(N,L) = \max_{(J,\phi,J',\phi')\in D}  \abs{J' - \widetilde{J'}(J,\phi'; N, L)},\]
where $J'$ is the numerical value (taken as the ground truth), and $\widetilde{J'}$ is the approximate value obtained from Equation~\eqref{eq:tm:J}.
The degree $(N,L)$ of the series~\eqref{eq:FP} is optimized by choosing the value that minimizes the error,
\[ (N,L) = \argmin_{\substack{2\leq N\leq 65 \\ 0\leq L\leq 12}} \error_J(N,L).\]

Once the optimal degree $(N,L)$ of the series~\eqref{eq:FP} has been determined, we can measure the error in the polynomial series~\eqref{eq:omega_approx} as
\[ \error_\phi(K) = \max_{(J,\phi,J',\phi')\in D}  \abs{\phi' - \widetilde{\phi'}(J,\phi; K)}, \]
where $\phi'$ is the numerical value (taken as the ground truth), and $\widetilde{\phi'}$ is the approximate value obtained from Equation~\eqref{eq:tm:phi}.
The degree $K$ of the series~\eqref{eq:omega_approx} is optimized choosing the value that minimizes the error,
\[ K = \argmin_{0\leq K\leq 12} \error_\phi(K).\]

\begin{table}
\centering
\begin{tabular}{lcccc}
\toprule
            & \multicolumn{2}{c}{polynomial--Fourier series~\eqref{eq:FP}} & \multicolumn{2}{c}{polynomial series~\eqref{eq:omega_approx}} \\
\cmidrule(r){2-3} \cmidrule(r){4-5} 
            & $(N,L)$           & $\error_J(N,L)$       & $K$   & $\error_\phi(K)$ \\
\midrule
$\tM_1$     & $(8,4)$           & $0.0084$              & $6$   & $0.0112$ \\
$\tM_2$     & $(8,4)$           & $0.0056$              & $5$   & $0.0037$ \\
\midrule
$\tM_{11}$     & $(14,5)$           & $0.0389$              & $11$   & $0.0236$ \\
$\tM_{12}$     & $(16,3)$           & $0.0563$              & $5$   & $0.0317$ \\
$\tM_{21}$     & $(22,5)$           & $0.0091$              & $2$   & $0.0045$ \\
$\tM_{22}$     & $(40,8)$           & $0.3097$              & $2$   & $0.0609$ \\
\bottomrule
\end{tabular}
\caption{Optimal degree $(N,L)$ of the polynomial--Fourier series~\eqref{eq:FP} and associated approximation error $\error_J(N,L)$. Optimal degree $K$ of the polynomial series~\eqref{eq:omega_approx} and associated approximation error $\error_\phi(K)$. }
\label{tab:FP_degree}
\end{table}

For each of the transition maps, Table~\ref{tab:FP_degree} lists the degree $(N,L)$ and $K$ that minimizes the approximation error $\error_J(N,L)$ and $\error_\phi(K)$.
As expected, the 2-round transition maps require a higher degree approximation than the 1-round transition maps. 
Notice that all approximation errors are kept fairly low, except $\error_J$ in the particular case of $\tM_{22}$. This is natural since $\tM_{22}$ has very large oscillations in $J'$, as seen in Figure~\ref{fig:curves}.

\begin{figure}
\begin{subfigure}{0.49\textwidth}
    \centering
	\resizebox{\linewidth}{!}{\includegraphics{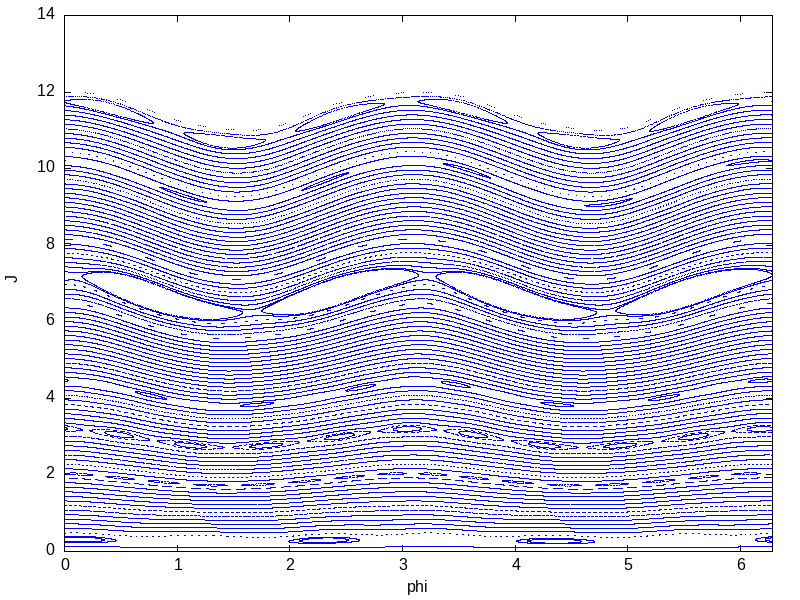}}
\end{subfigure}
\hfill
\begin{subfigure}{0.49\textwidth}
    \centering
	\resizebox{\linewidth}{!}{\includegraphics{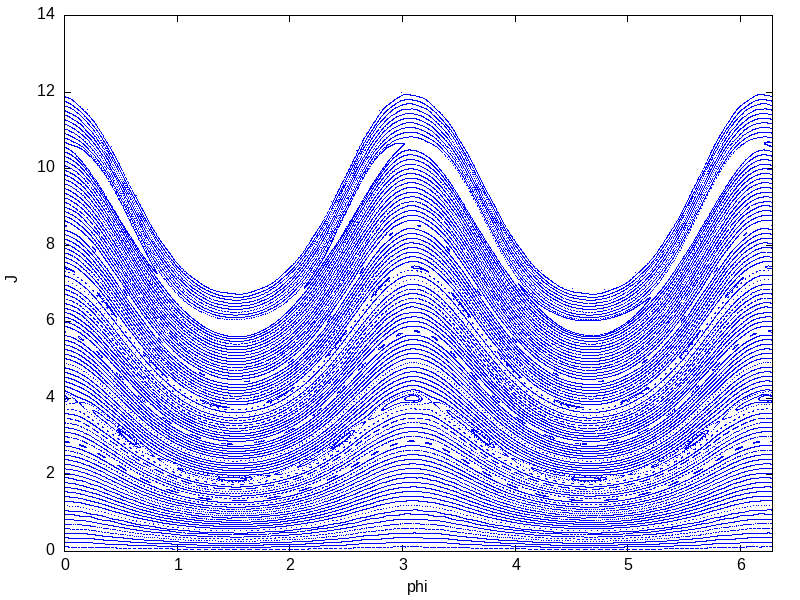}}
\end{subfigure}
\caption{Phase portraits of the transition map $\tM_{11}$ (left) and $\tM_{22}$ (right).}
\label{fig:phase_port_SM}
\end{figure}

From this point on, we use the semi-analytical approximation to evaluate the transition maps in the domain $\domain$. Each transition map $\tM$ uses its optimal degree listed in Table~\ref{tab:FP_degree}.
This allows us to iterate $\tM$ repeatedly in $\domain$. For example, Figure~\ref{fig:phase_port_SM} shows the phase portraits of 2-round transition maps $\tM_{11}$ and $\tM_{22}$.

\section{Shortest-time vertical drift guiding orbits in the SR3BP}
\label{sec:Shortest-time}
In this section, we apply the Shortest-Time Algorithm introduced in~\cite{DelshamsGR26} to produce vertical drift \emph{guiding orbits}, i.e., orbits of the iterated function system $\{ \iM, \tM_{11}, \tM_{12}, \tM_{21}, \tM_{22} \}$ whose action $J$ increases from $J=1$ to $J>12$. 

In terms of the inner flow of the SR3BP, an application of the inner map~\eqref{eq:inner map} corresponds to the integration of an initial condition $(J,  \phip=0,  \phiv)\in \NHIMhred$ during the amount of time 
it takes to return to the global section $\SecLocal $ within $U$. Thus, each iterate of the inner map takes time
$\tin = 2\pi/\nup(J)$.
Numerically, for $0< J< 12$ we find that $2.0764 < \nup(J) < 2.0795$, and therefore the inner time is bounded by
\[ 3.0215 < \tin < 3.0261. \]

From Section~\ref{sec:numerical_TM}, we have the transition time $\tout$ for all homoclinic trajectories starting at invariant tori $J=1,2,\dotsc,12$. The results are shown in Table~\ref{tab:tout}. 
Notice that the transition time of \emph{one} 2-round homoclinic is considerably shorter than the transition time of \emph{two} 1-round homoclinic trajectories.
\begin{table}[ht!]
	\centering
   	\begin{tabular}{cc}
		\toprule
		$\tM_1$ & $\tM_2$ \\
		\midrule
		$8.32\leq\tout^1\leq 8.52$ & $8.00\leq\tout^2\leq 8.21$ \\
		\bottomrule
	\end{tabular}

\vspace{1em}

	\begin{tabular}{cccc}
		\toprule
		$\tM_{11}$ & $\tM_{12}$ & $\tM_{21}$ & $\tM_{22}$ \\
		\midrule
        $11.02\leq\tout^{11}\leq 11.47$ & $10.68\leq\tout^{12}\leq 10.72$ &
        $10.61\leq\tout^{21}\leq 10.67$ & $9.36\leq\tout^{22}\leq 9.81$ \\
		\bottomrule
	\end{tabular}
	\caption{Transition times $\tout$ for 1-round and 2-round homoclinics.}
	\label{tab:tout}
\end{table}

Using the previous time estimates, we can estimate the \textit{total drift time} of the orbit as
\[ t = n_0 \tin + n_{11} \tout^{11} + n_{12} \tout^{12} + n_{21} \tout^{21} + n_{22} \tout^{22}, \]
where $n_0$ and $n_{ij}$ denote the number of iterations of $\iM$ and $\tM_{ij}$, respectively.

Consider all the orbits of the IFS $\{ \iM, \tM_{11}, \tM_{12}, \tM_{21}, \tM_{22} \}$ that drift from $J=1$ to $J>12$.
The Shortest-Time Algorithm looks for the orbit with the shortest total drift time. The main idea of the algorithm is the following. 

The domain $\domain = \{ (J, \phi)\colon\ J\in[1,12] \text{ and } \phi\in[0,2\pi) \}$ is uniformly partitioned into $50 \times 50$ cells (rectangles).
Introduce a directed graph $G=\langle V,E\rangle$ whose vertices $V$ represent the different cells.
An edge $e\in E$ from $u\in V$ to $v\in V$ means that the center point $(J,\phi)$ of cell $u$ is mapped into cell $v$ either by $\iM$ or by one of $\tM_{ij}$. In each case, the edge records the `distance' between cells, defined as the integration time corresponding to applying $\iM$ or $\tM_{ij}$, respectively.
Given a source cell $s$ and a destination cell $d$, the classical \emph{Dijkstra's algorithm}~\cite{Dijkstra59} applied to $G$ provides the shortest (directed) path in the graph from $s$ to $d$ in terms of the distance defined above.

The interested reader is referred to~\cite[Section 12.2]{DelshamsGR26} for a detailed explanation of the algorithm.

\begin{figure}
\begin{subfigure}{0.49\textwidth}
    \centering
	\resizebox{\linewidth}{!}{\includegraphics{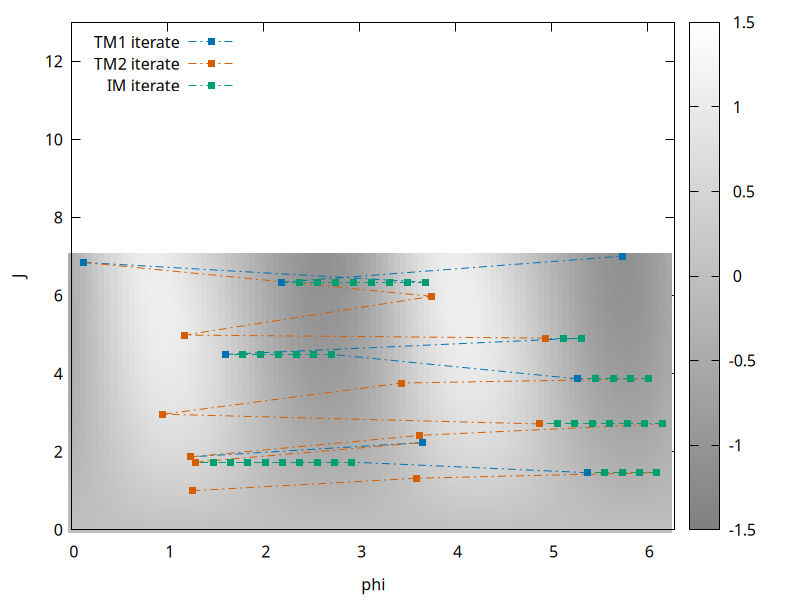}}
    \caption{Using 1-round transition maps. Total drift time: 41.3 years.}
    \label{fig:diffusion_shortest_path_1round}
\end{subfigure}
\hfill
\begin{subfigure}{0.49\textwidth}
    \centering
	\resizebox{\linewidth}{!}{\includegraphics{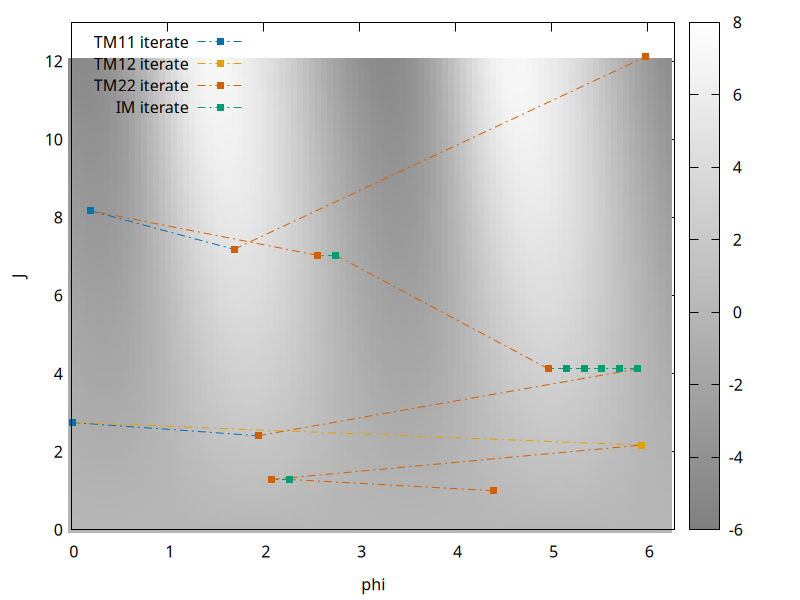}}
    \caption{Using 2-round transition maps. Total drift time: 17.5 years.}
    \label{fig:diffusion_shortest_path_2rounds}
\end{subfigure}
\caption{Shortest-time drift orbit found by iterating the IFS $\{\iM, \tM_1, \tM_2\}$ (left) and $\{ \iM, \tM_{11}, \tM_{12}, \tM_{21}, \tM_{22} \}$ (right). Consecutive iterates are joined by dashed segments to help visualize the orbit.}
\label{fig:diffusion_shortest_path}
\end{figure}

Figure~\ref{fig:diffusion_shortest_path} shows the shortest-time drift orbit found by iterating the IFS $\{\iM, \tM_1, \tM_2\}$ (1-round transition maps), and the one found by iterating the IFS $\{ \iM, \tM_{11}, \tM_{12}, \tM_{21}, \tM_{22} \}$ (2-round transition maps). 

With 1-round transition maps, the orbit drifts from $J=1$ to $J>7$ using $n_0=40$ iterates of the inner map $\iM$, $n_1=6$ iterates of $\tM_1$, and $n_2=11$ iterates of $\tM_2$.
It has total drift time $t \approx 259.5$ normalized time units, i.e., 41.3 years in physical units for the Sun--Earth SR3BP. 
The average drift speed is $0.145$ $J$-units per year.

With 2-round transition maps, the orbit drifts from $J=1$ to $J>12$ using $n_0=7$, $n_{11}=2$, $n_{12}=1$, $n_{21}=0$, and $n_{22}=6$, respectively. It has total drift time $t \approx 110.2$ normalized time units, i.e., 17.5 years.
The average drift speed is $0.628$ $J$-units per year.

Consider the IFS $\{ \iM, \tM_{11}, \tM_{12}, \tM_{21}, \tM_{22} \}$ (Figure~\ref{fig:diffusion_shortest_path_2rounds}).
Heuristically, one can explain the choice of shortest-time drift orbit as follows. 
As seen in Section~\ref{sec:homoclinics}, $\tM_{22}$ has the largest jumps in action $J$ among all four transition maps. We look for the subdomain $\domain_+ = \left\{ (J,\phi)  : J'-J>0 \right\} \subset \domain$ where $\tM_{22}$ gains action. Figure~\ref{fig:diffusion_shortest_path_2rounds} represents the action gain $\Delta I = I'-I$ of $\tM_{22}$ using a grayscale palette. In the lighter domain, the action gain is large and positive, while in the darker domain it is large and negative. Indeed, there are two vertical light strips, which we call the \emph{drift highways}, in analogy with the ``highways" introduced in~\cite{DelshamsS17,DelshamsS18}.

To optimize the orbit, the algorithm naturally applies $\tM_{22}$ within the drift highways (red iterates). Outside of the drift highways, the algorithm combines the other maps ($\iM, \tM_{11}, \tM_{12}, \tM_{21}$) to return to the drift highways as quickly as possible (and losing as little action as possible in the process).

The same happens for $\{\iM, \tM_1, \tM_2\}$ in Figure~\ref{fig:diffusion_shortest_path_1round}, but in this case it is $\tM_2$ that has the largest jumps and drives the optimization process.

\begin{figure}
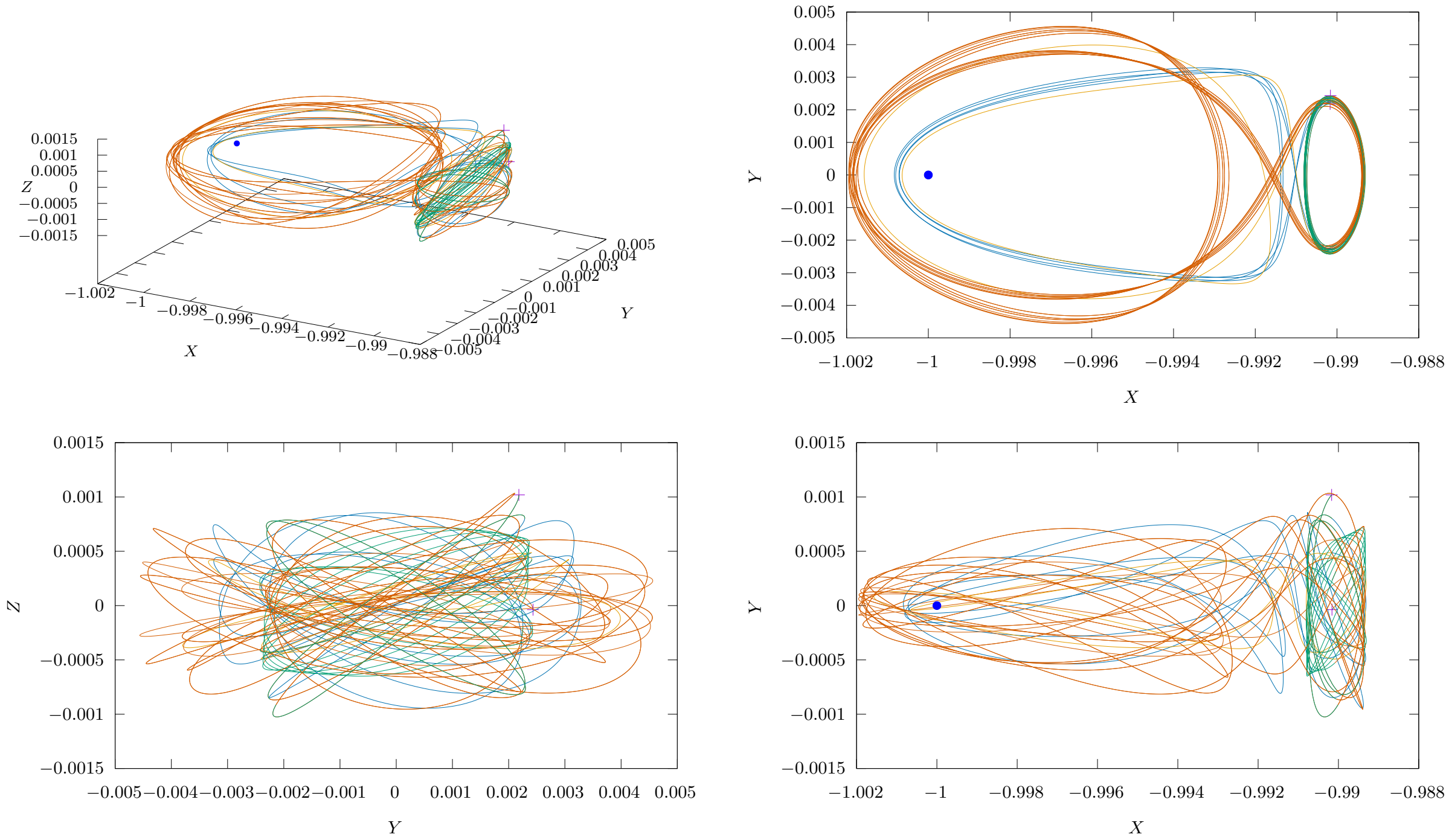

\begin{subfigure}{0.49\textwidth}
\scriptsize
    \centering
	\resizebox{\linewidth}{!}{\input{figs/pseudo_orbit_refined}}
\end{subfigure}
\hfill
\begin{subfigure}{0.49\textwidth}
\footnotesize
    \centering
	\resizebox{\linewidth}{!}{\input{figs/pseudo_orbit_refined_XY}}
\end{subfigure}
~
\begin{subfigure}{0.49\textwidth}
\footnotesize
    \centering
	\resizebox{\linewidth}{!}{\input{figs/pseudo_orbit_refined_YZ}}
\end{subfigure}
\hfill
\begin{subfigure}{0.49\textwidth}
\footnotesize
    \centering
	\resizebox{\linewidth}{!}{\input{figs/pseudo_orbit_refined_XZ}}
\end{subfigure}
\caption{SR3BP shortest-time drift trajectory corresponding to the guiding orbit of Figure~\ref{fig:diffusion_shortest_path_2rounds}. The different orbit segments are color-coded like their corresponding transition maps ($\tM_{11}$ blue, $\tM_{12}$ orange, $\tM_{22}$ red) and inner map ($\iM$ green). The initial and final points of the trajectory are marked with a `+'.}
\label{fig:pseudo_orbit_refined}
\end{figure}

Once the optimal IFS drift orbit has been selected, it is straightforward to recover the corresponding SR3BP pseudo-trajectory, composed of homoclinic segments (corresponding to transition map iterates) and \emph{Lissajous orbit segments} (corresponding to inner map iterates). Finally, using the methodology developed in~\cite{AndersonDGR26}, more precisely the Theorem~1 about analytical shadowing of a guiding orbit of transition maps, we can refine this pseudo-orbit into a true trajectory of the SR3BP that shadows the pseudo-orbit, and our main result, Theorem~\ref{thm:main}, follows. See Figure~\ref{fig:pseudo_orbit_refined}.

\section*{Acknowledgements}
This work is partially supported by the Spanish grant PID-2024-158570NB-100 funded by MCIN/\-AEI/\-10.13039/\-501100011033 and ``ERDF A way of making Europe'', and by the Catalan grant 2025 SGR 00447. 

\bibliographystyle{alphaabbrv}
\bibliography{mybiblio}

@article{BarcelonaHM26,
      title={On the structure of the sets of connections between libration points and some applications}, 
      author={Miquel Barcelona and Àlex Haro and Josep-Maria Mondelo},
      year={2026},
      journal={arXiv preprint},
      archivePrefix={arXiv},
      primaryClass={math.DS},
      url={https://arxiv.org/abs/2611.15361}, 
      note={\url{https://arxiv.org/abs/2611.15361}}
}

@article {Guckenheimer74,
    AUTHOR = {Guckenheimer, J.},
     TITLE = {Isochrons and phaseless sets},
   JOURNAL = {J. Math. Biol.},
  FJOURNAL = {Journal of Mathematical Biology},
    VOLUME = {1},
      YEAR = {1974/75},
    NUMBER = {3},
     PAGES = {259--273},
      ISSN = {0303-6812,1432-1416},
   MRCLASS = {58F99 (92A05)},
  MRNUMBER = {410806},
MRREVIEWER = {Nils\ Andreas\ Baas},
       DOI = {10.1007/BF01273747},
       URL = {https://doi-org.recursos.biblioteca.upc.edu/10.1007/BF01273747},
}

@article {LlibreMS85,
    AUTHOR = {Llibre, Jaume and Mart\'inez, Regina and Sim\'o, Carles},
     TITLE = {Transversality of the invariant manifolds associated to the
              {L}yapunov family of periodic orbits near {$L_2$} in the
              restricted three-body problem},
   JOURNAL = {J. Differential Equations},
  FJOURNAL = {Journal of Differential Equations},
    VOLUME = {58},
      YEAR = {1985},
    NUMBER = {1},
     PAGES = {104--156},
      ISSN = {0022-0396,1090-2732},
   MRCLASS = {58F05 (70F07)},
  MRNUMBER = {791842},
MRREVIEWER = {Richard\ C.\ Churchill},
       DOI = {10.1016/0022-0396(85)90024-5},
       URL = {https://doi-org.recursos.biblioteca.upc.edu/10.1016/0022-0396(85)90024-5},
}

@incollection {Simo98,
    AUTHOR = {Sim\'o, Carles},
     TITLE = {Effective computations in {H}amiltonian dynamics},
 BOOKTITLE = {M\'ecanique c\'eleste},
    SERIES = {SMF Journ. Annu.},
    VOLUME = {1996},
     PAGES = {23},
 PUBLISHER = {Soc. Math. France, Paris},
      YEAR = {1996},
   MRCLASS = {70F07 (58F05 70-08 70H05)},
  MRNUMBER = {1457296},
MRREVIEWER = {A.\ D.\ Bruno},
}

@incollection{Simo99,
  author    = {Sim{\'o}, Carles},
  title     = {Dynamical systems methods for space missions on a vicinity of collinear libration points},
  booktitle = {Hamiltonian Systems with Three or More Degrees of Freedom},
  editor    = {Sim{\'o}, Carles},
  series    = {NATO ASI Series C},
  volume    = {533},
  publisher = {Kluwer Academic Publishers},
  pages     = {223--241},
  year      = {1999}
}

@article{Heiligers18,
  author  = {Heiligers, Jeannette},
  title   = {Homo- and Heteroclinic Connections in the Planar Solar-Sail {Earth--Moon} Three-Body Problem},
  journal = {Front. Appl. Math. Stat.},
  fjournal = {Frontiers in Applied Mathematics and Statistics},
  year    = {2018},
  volume  = {4},
  pages   = {42},
  doi     = {10.3389/fams.2018.00042}
}

@inproceedings{KoonLMR00,
  author    = {Koon, Wang Sang and Lo, Martin W. and Marsden, Jerrold E. and Ross, Shane D.},
  title     = {Dynamical Systems, the Three-Body Problem and Space Mission Design},
  booktitle = {Equadiff 99: Proceedings of the International Conference on Differential Equations},
  editor    = {Fiedler, Bernold and Gr{\"o}ger, Konrad and Sprekels, J{\"u}rgen},
  year      = {2000},
  pages     = {1167--1181},
  publisher = {World Scientific},
  address   = {Singapore},
  doi       = {10.1142/9789812792617_0222}
}

@article {KoonLMR00a,
    AUTHOR = {Koon, Wang Sang and Lo, Martin W. and Marsden, Jerrold E. and
              Ross, Shane D.},
     TITLE = {Heteroclinic connections between periodic orbits and resonance
              transitions in celestial mechanics},
   JOURNAL = {Chaos},
  FJOURNAL = {Chaos. An Interdisciplinary Journal of Nonlinear Science},
    VOLUME = {10},
      YEAR = {2000},
    NUMBER = {2},
     PAGES = {427--469},
      ISSN = {1054-1500,1089-7682},
   MRCLASS = {70F07 (37C29 37N05 70K44)},
  MRNUMBER = {1765636},
MRREVIEWER = {Ana\ Nunes},
       DOI = {10.1063/1.166509},
       URL = {https://doi-org.recursos.biblioteca.upc.edu/10.1063/1.166509},
}

@article{HowellBL97,
  author  = {Howell, Kathleen C. and Barden, Brian T. and Lo, Martin W.},
  title   = {Application of Dynamical Systems Theory to Trajectory Design for a Libration Point Mission},
  journal   = {J. Astronaut. Sci.},
  fjournal  = {The Journal of the Astronautical Sciences},
  year    = {1997},
  volume  = {45},
  number  = {2},
  pages   = {161--178},
  doi     = {10.1007/BF03546374}
}

@article{AndersonDGR26,
  author  = {Anderson, Rodney L. and Delshams, Amadeu and Gidea, Marian and Roldan, Pablo},
  title   = {Effective shadowing of transition maps for a Hamiltonian saddle-center-center equilibrium},
  journal = {arXiv preprint},
  year    = {2026},
  note={\url{https://arxiv.org/abs/2610.16404}}
}

@book {GomezLMS01,
    AUTHOR = {G\'omez, G. and Llibre, J. and Mart\'inez, R. and Sim\'o, C.},
     TITLE = {Dynamics and mission design near libration points. {V}ol.
              {I}.},
    SERIES = {World Scientific Monograph Series in Mathematics},
    VOLUME = {2},
      NOTE = {Fundamentals: the case of collinear libration points,
              With a foreword by Walter Flury},
 PUBLISHER = {World Scientific Publishing Co., Inc., River Edge, NJ},
      YEAR = {2001},
     PAGES = {xviii+443},
      ISBN = {981-02-4285-9},
   MRCLASS = {70M20 (37N05 70-08 70F07 70F15)},
  MRNUMBER = {1867240},
MRREVIEWER = {Wang\ Sang\ Koon},
       DOI = {10.1142/9789812810632\_bmatter},
       URL = {https://doi-org.recursos.biblioteca.upc.edu/10.1142/9789812810632_bmatter},
}

@article{LoWBHMCR01,
  author    = {Lo, M. W. and Williams, B. G. and Bollman, W. E. and Han, D. and Muellerschoen, Y. and Cruikshank, D. and Roby, B.},
  title     = {Genesis Mission Design},
  journal   = {J. Astronaut. Sci.},
  fjournal  = {The Journal of the Astronautical Sciences},
  volume    = {49},
  number    = {1},
  pages     = {169--184},
  year      = {2001}
}

@article {CanaliasM06,
    AUTHOR = {Canalias, E. and Masdemont, J. J.},
     TITLE = {Homoclinic and heteroclinic transfer trajectories between
              planar {L}yapunov orbits in the {S}un-{E}arth and {E}arth-{M}oon
              systems},
   JOURNAL = {Discrete Contin. Dyn. Syst.},
  FJOURNAL = {Discrete and Continuous Dynamical Systems},
    VOLUME = {14},
      YEAR = {2006},
    NUMBER = {2},
     PAGES = {261--279},
      ISSN = {1078-0947,1553-5231},
   MRCLASS = {70F07 (34C37 37C29 37N05 70F15)},
  MRNUMBER = {2163533},
MRREVIEWER = {Ana\ Nunes},
       DOI = {10.3934/dcds.2006.14.261},
       URL = {https://doi-org.recursos.biblioteca.upc.edu/10.3934/dcds.2006.14.261},
}

@article {DelshamsGR13,
    AUTHOR = {Delshams, Amadeu and Gidea, Marian and Rold\'an, Pablo},
     TITLE = {Transition map and shadowing lemma for normally hyperbolic
              invariant manifolds},
   JOURNAL = {Discrete Contin. Dyn. Syst.},
  FJOURNAL = {Discrete and Continuous Dynamical Systems},
    VOLUME = {33},
      YEAR = {2013},
    NUMBER = {3},
     PAGES = {1089--1112},
      ISSN = {1078-0947,1553-5231},
   MRCLASS = {37D10 (34C37 34C45 37N05 70F07 70H05)},
  MRNUMBER = {2988936},
MRREVIEWER = {Jaap\ Eldering},
       DOI = {10.3934/dcds.2013.33.1089},
       URL = {https://doi-org.recursos.biblioteca.upc.edu/10.3934/dcds.2013.33.1089},
}

@article {DelshamsGR16,
    AUTHOR = {Delshams, Amadeu and Gidea, Marian and Roldan, Pablo},
     TITLE = {Arnold's mechanism of diffusion in the spatial circular
              restricted three-body problem: a semi-analytical argument},
   JOURNAL = {Phys. D},
  FJOURNAL = {Physica D. Nonlinear Phenomena},
    VOLUME = {334},
      YEAR = {2016},
     PAGES = {29--48},
      ISSN = {0167-2789,1872-8022},
   MRCLASS = {70F07 (37N05 70M20)},
  MRNUMBER = {3545968},
MRREVIEWER = {Lei\ Zhao},
       DOI = {10.1016/j.physd.2016.06.005},
       URL = {https://doi-org.recursos.biblioteca.upc.edu/10.1016/j.physd.2016.06.005},
}

@article {DelshamsGR26,
    AUTHOR = {Delshams, Amadeu and Gidea, Marian and Roldan, Pablo},
     TITLE = {Semi-analytic construction of global transfers between
              quasi-periodic orbits in the spatial {R}3{BP}},
   JOURNAL = {Commun. Nonlinear Sci. Numer. Simul.},
  FJOURNAL = {Communications in Nonlinear Science and Numerical Simulation},
    VOLUME = {152},
      YEAR = {2026},
     PAGES = {Paper No. 109220, 34},
      ISSN = {1007-5704,1878-7274},
   MRCLASS = {70F07 (34C25)},
  MRNUMBER = {4950183},
       DOI = {10.1016/j.cnsns.2025.109220},
       URL = {https://doi-org.recursos.biblioteca.upc.edu/10.1016/j.cnsns.2025.109220},
}

@article {DelshamsG96,
    AUTHOR = {Delshams, Amadeu and Guti\'errez, Pere},
     TITLE = {Estimates on invariant tori near an elliptic equilibrium point
              of a {H}amiltonian system},
   JOURNAL = {J. Differential Equations},
  FJOURNAL = {Journal of Differential Equations},
    VOLUME = {131},
      YEAR = {1996},
    NUMBER = {2},
     PAGES = {277--303},
      ISSN = {0022-0396,1090-2732},
   MRCLASS = {58F27 (34C30 58F30 70H05)},
  MRNUMBER = {1419016},
MRREVIEWER = {Luigi\ Chierchia},
       DOI = {10.1006/jdeq.1996.0165},
       URL = {https://doi-org.recursos.biblioteca.upc.edu/10.1006/jdeq.1996.0165},
}

@article {Dijkstra59,
	AUTHOR = {Dijkstra, E. W.},
	TITLE = {A note on two problems in connexion with graphs},
	JOURNAL = {Numer. Math.},
	FJOURNAL = {Numerische Mathematik},
	VOLUME = {1},
	YEAR = {1959},
	PAGES = {269--271},
	ISSN = {0029-599X,0945-3245},
	MRCLASS = {05.00},
	MRNUMBER = {107609},
	MRREVIEWER = {D.\ Gale},
	DOI = {10.1007/BF01386390},
	URL = {https://doi.org/10.1007/BF01386390},
}

@article {JorbaM99,
	AUTHOR = {Jorba, \`{A}ngel and Masdemont, Josep},
	TITLE = {Dynamics in the center manifold of the collinear points of the
	restricted three body problem},
	JOURNAL = {Phys. D},
	FJOURNAL = {Physica D. Nonlinear Phenomena},
	VOLUME = {132},
	YEAR = {1999},
	NUMBER = {1-2},
	PAGES = {189--213},
	ISSN = {0167-2789,1872-8022},
	MRCLASS = {70F07 (37J99 37N05 70H05)},
	MRNUMBER = {1705705},
	DOI = {10.1016/S0167-2789(99)00042-1},
	URL = {https://doi.org/10.1016/S0167-2789(99)00042-1},
}

@article {DelshamsS17,
    AUTHOR = {Delshams, Amadeu and Schaefer, Rodrigo G.},
     TITLE = {Arnold diffusion for a complete family of perturbations},
   JOURNAL = {Regul. Chaotic Dyn.},
  FJOURNAL = {Regular and Chaotic Dynamics. International Scientific
              Journal},
    VOLUME = {22},
      YEAR = {2017},
    NUMBER = {1},
     PAGES = {78--108},
      ISSN = {1560-3547,1468-4845},
   MRCLASS = {37J40 (70H33)},
  MRNUMBER = {3607642},
MRREVIEWER = {Qinbo\ Chen},
       DOI = {10.1134/S1560354717010051},
       URL = {https://doi.org/10.1134/S1560354717010051},
}

@article {DelshamsS18,
    AUTHOR = {Delshams, Amadeu and Schaefer, Rodrigo G.},
     TITLE = {Arnold diffusion for a complete family of perturbations with
              two independent harmonics},
   JOURNAL = {Discrete Contin. Dyn. Syst.},
  FJOURNAL = {Discrete and Continuous Dynamical Systems},
    VOLUME = {38},
      YEAR = {2018},
    NUMBER = {12},
     PAGES = {6047--6072},
      ISSN = {1078-0947,1553-5231},
   MRCLASS = {37J40 (70H09)},
  MRNUMBER = {3917800},
MRREVIEWER = {Patricia\ Yanguas},
       DOI = {10.3934/dcds.2018261},
       URL = {https://doi.org/10.3934/dcds.2018261},
}

@article {DelshamsLS06a,
    AUTHOR = {Delshams, Amadeu and de la Llave, Rafael and Seara, Tere M.},
     TITLE = {A geometric mechanism for diffusion in {H}amiltonian systems
              overcoming the large gap problem: heuristics and rigorous
              verification on a model},
   JOURNAL = {Mem. Amer. Math. Soc.},
  FJOURNAL = {Memoirs of the American Mathematical Society},
    VOLUME = {179},
      YEAR = {2006},
    NUMBER = {844},
     PAGES = {viii+141},
      ISSN = {0065-9266,1947-6221},
   MRCLASS = {37J40 (70H09)},
  MRNUMBER = {2184276},
MRREVIEWER = {Jean-Pierre\ Marco},
       DOI = {10.1090/memo/0844},
       URL = {https://doi.org/10.1090/memo/0844},
}

@article {DelshamsLS00,
    AUTHOR = {Delshams, Amadeu and de la Llave, Rafael and Seara, Tere M.},
     TITLE = {A geometric approach to the existence of orbits with unbounded
              energy in generic periodic perturbations by a potential of
              generic geodesic flows of {${\bf T}^2$}},
   JOURNAL = {Comm. Math. Phys.},
  FJOURNAL = {Communications in Mathematical Physics},
    VOLUME = {209},
      YEAR = {2000},
    NUMBER = {2},
     PAGES = {353--392},
      ISSN = {0010-3616,1432-0916},
   MRCLASS = {37J40 (53D25)},
  MRNUMBER = {1737988},
MRREVIEWER = {Mikhail\ B.\ Sevryuk},
       DOI = {10.1007/PL00020961},
       URL = {https://doi.org/10.1007/PL00020961},
}

@article {CapinskiR12,
    AUTHOR = {Capi\'nski, Maciej J. and Rold\'an, Pablo},
     TITLE = {Existence of a center manifold in a practical domain around
              {$L_1$} in the restricted three-body problem},
   JOURNAL = {SIAM J. Appl. Dyn. Syst.},
  FJOURNAL = {SIAM Journal on Applied Dynamical Systems},
    VOLUME = {11},
      YEAR = {2012},
    NUMBER = {1},
     PAGES = {285--318},
      ISSN = {1536-0040},
   MRCLASS = {37D10 (34C45 37G05 37N05 70F07 70F15 70K45)},
  MRNUMBER = {2902618},
MRREVIEWER = {Marian\ Gidea},
       DOI = {10.1137/100810381},
       URL = {https://doi-org.recursos.biblioteca.upc.edu/10.1137/100810381},
}

@article {BarcelonaHaroMondelo24,
	AUTHOR = {Barcelona, Miquel and Haro, Alex and Mondelo, Josep-Maria},
	TITLE = {Semianalytical computation of heteroclinic connections between
	center manifolds with the parameterization method},
	JOURNAL = {SIAM J. Appl. Dyn. Syst.},
	FJOURNAL = {SIAM Journal on Applied Dynamical Systems},
	VOLUME = {23},
	YEAR = {2024},
	NUMBER = {1},
	PAGES = {98--126},
	ISSN = {1536-0040},
	MRCLASS = {37C29 (37M99 37N05 70F07)},
	MRNUMBER = {4684694},
	DOI = {10.1137/23M1547883},
	URL = {https://doi.org/10.1137/23M1547883},
}

@article{Lo:2002b,
  author =        {Martin W. Lo},
  journal =       {Spaceflight Now},
  month =         {July},
  title =         {Making Space Travel Simpler With The Interplanetary
                   Highway},
  year =          {2002},
}

@phdthesis{Barcelona26thesis,
  author      = {Miquel Barcelona},
  title       = {Systematic approaches to the computation
of heteroclinic connections between the center manifolds of the collinear libration points of the RTBP},
  school  = {Universitat Autònoma de Barcelona},
  year    = {2026},
  address = {Barcelona, Spain},
  type    = {{PhD} dissertation},
  note    = {\url{https://hdl.handle.net/10803/698840}}  
}

@inproceedings{michaels2026space,
  title     = {Space {W}eather {O}bservations at ${L}_1$ to {A}dvance {R}eadiness--1 ({SOLAR}-1) Mission Maneuver Support Operations Results and Experiences},
  author    = {Michaels, Adam and Farres, Ariadna and Folta, David and Mesarch, Rebecca and Marquis, Peter and Rashied, Taabish and Sours, Sarah and Doran, Patrick},
  booktitle = {2026 AAS/AIAA Astrodynamics Specialist Conference},
  year      = {2026},
  month     = {jul},
  note      = {Available at NASA Technical Reports Server (nasa.gov)}
}

\end{document}